\documentclass[a4paper,11pt,oneside]{amsart}
\usepackage[english]{babel} 
\usepackage[T1]{fontenc} 
\usepackage[utf8x]{inputenc} 

\usepackage{amssymb,amsmath,amsfonts,amsxtra,amsthm} 
\usepackage{stmaryrd} 
\usepackage{mathtools} 
\usepackage{mathrsfs} 
\usepackage{cases} 
\usepackage[all]{xy} 

\usepackage{geometry} 
\usepackage{lmodern} 
\usepackage{xargs} 
\usepackage{graphicx} 
\PassOptionsToPackage{svgnames}{xcolor}
\usepackage[svgnames,table]{xcolor} 

\usepackage{fancyhdr}
\usepackage{etoolbox}
\usepackage{overpic}
\usepackage{bm}

\usepackage[
  style=alphabetic,
  backend=bibtex,
  maxbibnames=10,       
  maxcitenames=2,
  giveninits=true,
  terseinits=true,
  doi=true,
  url=false,
  isbn=false,
  eprint=true,           
  hyperref = true
]{biblatex}
\renewbibmacro{in:}{%
  \ifentrytype{article}{}{\printtext{\bibstring{in}\intitlepunct}}}
\DeclareFieldFormat[article,inbook,incollection,inproceedings,patent,thesis,unpublished]{title}{#1}
\DeclareFieldFormat[article,inbook,incollection,inproceedings,patent,thesis,unpublished]{citetitle}{#1}
\AtEveryBibitem{
  \clearfield{month}
  \clearfield{note}
  \clearlist{language}
}
\usepackage[colorlinks=true,citecolor=Magenta,linkcolor=Blue, urlcolor=Green, pdftoolbar=true,
bookmarksnumbered=true,
  bookmarksopen=true,
  bookmarksopenlevel=2,
  pdfstartview=Fit]{hyperref} 
\hypersetup{bookmarks=true}
\usepackage{bookmark}
\usepackage{subfig}

\newcommand{\ensemblenombre}[1]{\ensuremath{\mathbb{#1}}}

\newcommand{\Z}{\ensemblenombre{Z}}

\newcommand{\R}{\ensemblenombre{R}}
\newcommand{\C}{\ensemblenombre{C}}

\newcommand{\abs}[1]{\ensuremath{\left\lvert#1\right\rvert}}

\newcommand{\enstq}[2]{\ensuremath{\left\{#1\mathrel{}\middle|\mathrel{}#2\right\}}}
\newcommand{\prodscal}[2]{\ensuremath{\mathopen{\langle}#1\mathclose{}\mathpunct{},#2\mathclose{\rangle}}}

\newcommand{\intervalle}[4]{\ensuremath{\mathopen{#1}#2
		\mathclose{}\mathpunct{};#3
		\mathclose{#4}}}
\newcommand{\intervalleff}[2]{\intervalle{[}{#1}{#2}{]}}

\newcommand{\intervallefo}[2]{\intervalle{[}{#1}{#2}{[}}
\newcommand{\intervalleoo}[2]{\intervalle{]}{#1}{#2}{[}}

\newcommand{\restreinta}{\ensuremath{\mathclose{}|\mathopen{}}}

\newcommand{\piun}[1]{\pi_1({#1})}

\newcommand{\RP}[1]{\ensuremath{\R\mathbf{P}^{#1}}}
\newcommand{\Sn}[1]{\mathbf{S}^{#1}}

\newcommand{\Hn}[1]{\mathbf{H}^{#1}}

\newcommand{\Tn}[1]{\mathbf{T}^{#1}}

\newcommand{\Tan}[2]{\ensuremath{\mathrm{T}_{#1}#2}}

\newcommand{\dSancien}{\ensuremath{\mathrm{dS}^2}}

\newcommand{\dS}{\ensuremath{\mathbf{dS}^2}}

\newcommand{\mudS}{\ensuremath{\bm{g}}}

\newcommand{\Falpha}{\ensuremath{\mathcal{F}_\alpha}}
\newcommand{\Fbeta}{\ensuremath{\mathcal{F}_\beta}}

\newcommand{\odS}{\ensuremath{\mathsf{o}}}

\newcommand{\azero}{\ensuremath{\mathsf{a}}}
\newcommand{\bzero}{\ensuremath{\mathsf{b}}}
\newcommand{\m}{\ensuremath{g}}
\newcommand{\mzero}{\ensuremath{\mathsf{g}}}
\newcommand{\zero}{\ensuremath{\mathsf{0}}}

\newcommand{\Biorth}[2]{\ensuremath{\mathrm{O}\mathopen{(}#1\mathpunct,#2\mathclose{)}}}

\newcommand{\GL}[1]{\ensuremath{\mathrm{GL}_{#1}\mathopen{(}\R\mathclose{)}}}

\newcommand{\SL}[1]{\ensuremath{\mathrm{SL}_{#1}\mathopen{(}\R\mathclose{)}}}

\newcommand{\PSL}[1]{\ensuremath{\mathrm{PSL}_{#1}\mathopen{(}\R\mathclose{)}}}

\newcommand{\Bisozero}[2]{\ensuremath{\mathrm{SO}_0\mathopen{(}#1\mathpunct,#2\mathclose{)}}}

\newcommand{\orientation}[2]{\ensuremath{\mathsf{or}\mathopen{(}#1\mathpunct,#2\mathclose{)}}}
\newcommand{\angleLorentzien}[2]{\ensuremath{\sphericalangle\left(#1\mathpunct,#2\right)}}
\newcommand{\angleLorentziendepuis}[3]{\ensuremath{\sphericalangle_{#1}\left(#2\mathpunct,#3\right)}}
\newcommand{\axisH}[1]{\ensuremath{\mathrm{ax}_{\Hn{2}}\mathopen{(}#1\mathclose{)}}}
\newcommand{\axisdS}[1]{\ensuremath{\mathrm{ax}_{\dS}\mathopen{(}#1\mathclose{)}}}
\newcommand{\point}[1]{\ensuremath{\mathrm{pt}\mathopen{(}#1\mathclose{)}}}
\newcommand{\translation}[1]{\ensuremath{\mathrm{l}\mathopen{(}#1\mathclose{)}}}

\newcommand{\Homologie}[3]{\ensuremath{\mathrm{H}_{#1}\mathopen{(}#2\mathpunct,#3\mathclose{)}}}

\DeclareMathOperator{\tr}{tr}
\DeclareMathOperator{\id}{id}

\DeclareMathOperator{\Stab}{Stab}

\DeclareMathOperator{\Isom}{Isom}

\DeclareMathOperator{\hol}{hol}

\DeclareMathOperator{\arcosh}{arcosh}

\numberwithin{equation}{section}
\numberwithin{figure}{section}

\AtBeginDocument{}

\theoremstyle{definition}
\newtheorem{definition}{Definition}[section]

\theoremstyle{plain}

\newtheorem{theoremintro}{Theorem}

\newtheorem{lemma}[definition]{Lemma}

\newtheorem{fact}[definition]{Fact}

\theoremstyle{remark}

\newcommand{\Tz}{\Tn{2}\setminus{\left\{ \zero\right\}}}

\title[Geometrization by de Sitter tori]{Geometrization of $\PSL{2}$-characters of a one-holed torus by de Sitter structures}
\author{Florestan Martin-Baillon,
Martin Mion-Mouton
and Maxime Wolff}
\date{\today}


\definecolor{Cerulean}{RGB}{0,123,167}
\definecolor{CornflowerBlue}{RGB}{100,149,237}
\definecolor{NavyBlue}{RGB}{0,0,128}
\definecolor{DodgerBlue}{RGB}{30,144,255}
\definecolor{Fuchsia}{RGB}{255,0,255}
\definecolor{MediumTurquoise}{RGB}{72,209,204}

\newcommand{\flo}[1]{#1}
\newcommand{\tinmar}[1]{#1}
\newcommand{\maxime}[1]{#1}

\begin{document}
\address{Florestan Martin-Baillon,
Max-Planck Institute for Mathematics in the Sciences (Leipzig)}
\email{\href{mailto:florestan.martin-baillon@mis.mpg.de}{florestan.martin-baillon@mis.mpg.de}}
\urladdr{\url{https://florestanmartinbaillon.github.io/}}
\thanks{The research activities of
F. Martin-Baillon are
supported by the ERC
(ERC PosLieRep 101018839).}
\address{
Martin Mion-Mouton,
Institut de Mathématiques de Marseille}
\email{\href{mailto:martin.mion-mouton@univ-amu.fr}{martin.mion-mouton@univ-amu.fr}}
\urladdr{\url{https://www.i2m.univ-amu.fr/perso/martin.mion-mouton/index.html}}
\thanks{The research activities of
M. Mion-Mouton are
supported by the ANR 
(Projet-ANR-24-CE40-5065).}
\address{Maxime Wolff,
Institut de Mathématiques de Toulouse}
\email{\href{mailto:maxime.wolff@math.univ-toulouse.fr}{maxime.wolff@math.univ-toulouse.fr}}
\urladdr{\url{https://www.math.univ-toulouse.fr/~mwolff/index.html}}

\begin{abstract}
In this note we
show that
any
non-dihedral, Euler class zero
representation
of the fundamental group
of the once-punctured torus 
in $\PSL{2}$ sending the peripheral
curve to a hyperbolic element,
arises as the holonomy of
a singular de Sitter structure.
\end{abstract}

\maketitle

\section{Introduction}
\label{section-intro}
Representations of fundamental groups arise naturally from
geometric structures. One might conversely
be interested in such representations for their own sake,
and ask wether these topologico-algebraic 
objects encode a given geometric structure.
In this note we investigate the latter question
for representations
from the fundamental group
of the once-punctured torus to $\PSL{2}$,
and give them a new geometrical interpretation
by singular de Sitter structures.

\subsection{From geometric structures
to representations and back}
Starting from a smooth manifold,
we can endow it with additional \emph{geometric structures}.
A geometric structure is based on a \emph{model geometry},
a group $ G $ acting on a space $ X $,
and
consists of local charts isomorphic to this model geometry.
In this way,
any \emph{geometrical notion},
that is notions on $ X $ that are invariant by the action on $ G $,
can be defined on the manifold.

This notion dates back to the nineteenth century,
with the systematic study of the different geometries
discovered at the time,
in particular the close link between hyperbolic geometry
and Riemann surfaces.
It culminated with the
celebrated \emph{uniformisation theorem} which implies
\maxime{that every complex curve is naturally}
endowed with a geometric structure,
either spherical, Euclidian, or hyperbolic.
Since then,
it has proven to be a fundamental tool in low-dimensional geometry,
as exemplified by
the ambitious \emph{geometrization program} of Thurston.

\par As a geometric structure is by definition
locally trivial,
the existence and construction of such structures
is essentially a topological problem.
This is encoded in the \emph{holonomy} of a structure:
by following the transition between charts along a closed path,
we obtain a representation from the fundamental group
of the manifold to $ G $,
the holonomy, well-defined up to conjugacy.
While the data of the holonomy is not always equivalent to that
of the geometric structure (depending on the type of geometric
structures we consider),
the \emph{Ehresmann-Thurston principle} tends to assert that
the map $\mathrm{Hol}$, from the set of geometric structures
on a compact manifold $M$, to the representation space
$\mathrm{Hom}(\pi_1(M),G)/G$, has open image, and in any case
it is interesting to determine its image.

Hence the question of \emph{geometrization}
of representations:
\emph{which representations
can be obtained as the holonomy of a geometric structure ?}
\maxime{Restricting our attention to representations of
surface groups in $\PSL{2}$, this question has a long
history. Goldman \cite{Goldman88} classified the connected
components of the representation space; two of these components
are naturally identified with the Teichm\"uller space
of the surface, and consist of all the Fuchsian representations.
The representations in the other components can also be
interpreted as holonomies of various other geometric structures,
although never canonically. All non-elementary representations
of a closed surface group into $\mathrm{PSL}_2(\C)$ are the holonomies
of complex projective structures, by work of Gallo, Kapovich and
Marden
\cite{gallo_monodromy_2000}
(see also Le Fils \cite{lefilsPentagonRepresentationsComplex2023}).
This enabled to interpret non-elementary representations of
closed surface groups in $\PSL{2}$ as folded hyperbolic structures,
where the folding may occur at infinity (as in \cite{GoldmanProj})
or along a lamination of the surface
(see \cite{gueritaudCompactAntideSitter2015}).
}
The question of determining which
representations of the fundamental group of a surface
to $ \PSL{2} $
are the holonomy of a \emph{branched} hyperbolic structure
\maxime{
was raised by Tan \cite{TanBranched} and
is still open in general;
it is connected to a wealth of other problems in this area
\cite{goldmanHiggsBundlesGeometric2010}.}
\flo{
Recently, Deroin and Tholozan \cite{deroinHolonomiesHyperbolicSurfaces2026}
described exactly the representations which are holonomies of hyperbolic structures with one branch point of angle $4 \pi$,
} \maxime{and Lin \cite{Lin} was able to prove, among other results, that almost all
representations of intermediate Euler class are holonomies of branched hyperbolic structures.
}

\maxime{The question of determining the set of holonomies of a given
geometric structure on a surface, is intimately related to the study
of the action of the {\em modular group} (namely, the group
of isotopy classes of its homeomorphisms) on the corresponding
representation space. This action is always better understood when
we can interpret geometrically the representations, and conversely,
as the set of holonomies is naturally
invariant by this group, we can sometimes use the modular group to
put representations in a normal form,
which may be more easily interpreted as the holonomy of a geometric structure.
This is, for example, the strategy followed in the first half of the article
in \cite{gallo_monodromy_2000} by
Gallo, Kapovich and Marden; this is also something we will do here.}

\maxime{
Another geometric structure that gives rise to holonomies in $\PSL{2}$, is that of
{\em de Sitter} structures, and will be the subject of this article.
The systematic study of singular de Sitter structures was initiated by the second-named
author in \cite{mion-moutonRigiditySingularDeSitter2024}, and in the present
article we address the problem of determining the set of their holonomies,
in the simplest case where the surface is a torus, with one singularity.}

\subsection{Singular de Sitter structures}
\label{subsection-singulardeSitterintro}
The \emph{de Sitter} space $\dS$ studied in this note
is the two-dimensional Lorentzian space of constant
curvature $1$.\footnote{Which is unique
\maxime{up to}
coverings.}
\tinmar{It can be defined as the space of oriented geodesics
of the hyperbolic plane $\Hn{2}$, endowed with its unique 
pseudo-Riemannian metric invariant by the orientation-preserving 
isometry group of $\Hn{2}$, which happens to have Lorentzian signature
(see Subsection \ref{subsection-deSitterspace}
for more details).
We study in this paper the Lorentzian surfaces which are
locally isometric to $\dS$, called \emph{de-Sitter surfaces}
(see Paragraph \ref{subsubsection-dSsurfaces}
for more details).}
\par The de Sitter geometry has interesting
\maxime{relations}
with 
the dynamics of foliations,
as every de Sitter surface $S$ is naturally 
equipped with a pair 
$(\mathcal{F}_\alpha^S,\mathcal{F}_\beta^S)$ of
transverse foliations, called
\maxime{the} \emph{$\alpha$ and $\beta$
lightlike foliations}.
There is a topological obstruction for a closed surface to admit
a de Sitter structure, in the form of a 
Gau{\ss}-Bonnet equality. 
\tinmar{One 
can however
construct such structures on any
closed surface
by allowing singularities,
and the resulting structures
are called
\emph{singular de-Sitter structures}
(see Paragraph 
\ref{subsubsection-singulardeSitterclassA}
for more details).}
\par \tinmar{A singular
de Sitter torus $T$ is called \emph{class A}
if its lightlike foliations satisfy
the following dynamical restriction:
their asymptotic cycles are \emph{distinct}
(see Definition \ref{definition-classA}
for more details).
It is also equivalent 
(according to \cite[Lemma A.7 p.61]{
mion-moutonRigiditySingularDeSitter2024}
for instance) to say that 
$\mathcal{F}_\alpha^T$ and 
$\mathcal{F}_\beta^T$
do \emph{not} admit
two closed leaves 
$F_\alpha$ and $F_\beta$
which are freely homotopic up to orientation.}
It is not known yet
whether there exist singular de Sitter tori
which are not class A.
\par Since $\dS$ is the space
of oriented geodesics of the hyperbolic plane,
its isometry group is also isomorphic,
\maxime{up to finite index,} to
$\PSL{2}$.
The holonomy of a
\maxime{time and space-oriented (see section
\ref{subsubsection-deSitterspacefoliations} for details)}
de Sitter structure on $\Tn{2}$
with a unique singularity
at $\zero$,
is therefore a representation
from the fundamental group of 
$\Tn{2}\setminus\{\zero\}$
to $ \PSL{2} $,
and this article addresses the question of
which representations arise this way.
\begin{theoremintro}
\label{theoremintro}
A representation
$\pi_1(\Tn{2}\setminus\{\zero\})\to\PSL{2}$, sending the peripheral curve
to a hyperbolic element, and of Euler class zero,
is the holonomy of a class A
de Sitter structure 
on $\Tn{2}$ with a unique singularity
at $\zero$,
if and only if it is not dihedral.
\end{theoremintro}
The fundamental group of the once-punctured torus $ \Tz $ 
is isomorphic to a non-abelian free group on two generators
$ \pi_1(\Tz) \cong \left<a,b\right> $, and the
commutator $[a,b]$ is a loop around $\zero$, which we call
peripheral.

Given a representation $ \rho \in \mathrm{Hom} (\pi_1(\Tz),
\PSL{2})$,
the trace
$ \kappa(\rho) := \tr \rho \left( \left[ a,b \right] \right) $
is well-defined: we can pick any lifts of $ \rho(a) $ and $ \rho(b) $
in $ \SL{2} $
to compute the trace, and the resulting value does not depend
on the lifts we chose.
It is proved in~\cite{mion-moutonRigiditySingularDeSitter2024}
that the holonomy $ \rho $ of a de Sitter structure 
on $\Tn{2}$ with a unique singularity at $\zero$ satisfies
$ \kappa(\rho) > 2 $.
More precisely, if $ \theta>0 $ is the angle of the singularity,
we have $ \kappa(\rho) = 2 \cosh \theta $.

We say that $\rho$ is {\em dihedral} if its image $\rho(\langle a,b\rangle)$
is infinite, preserves a geodesic in $\Hn{2}$ and contains order-2 isometries
that reverse it. For a given $\theta>0$, there are only three conjugacy classes
of dihedral representations such that $\kappa(\rho)=\theta$:
one for which $ \rho(a) $ and $ \rho(b) $
are order $ 2 $ rotations with centers a distance $\theta/2$ from each
other, and the ones for which $ \rho(a) $ or $ \rho(b) $
is an order $ 2 $ rotation, and the other is an hyperbolic
element whose axis contains its center and has translation
length $\theta$.

We can also consider $\PSL{2}$ as a subgroup of $\mathrm{Homeo}(S^1)$
and lift $\rho(a)$ and $\rho(b)$ to $\mathrm{Homeo}(\R)$.
This defines a lift of $\rho([a,b])$ which does not depend either on
the choices; we can define the {\em Euler class} of $\rho$ to be
the translation number of this map (see \cite{BIW} for generalizations).

When $\rho([a,b])$ is hyperbolic, $\rho$ has Euler
class $-1$, $0$ or $1$. The representations of Euler class $\pm 1$
are the holonomies of
hyperbolic structures on the one-holed torus (which may be equipped with two
different orientations), see \cite{GoldmanThese}, and the Euler class equals
zero if and only if $\kappa(\rho)>2$: this is why we only consider
such representations here.

It should be noted that some of these representations
of Euler class $0$
are Fuchsian as well, and correspond to holonomies of hyperbolic structures
on a pair of pants
\maxime{(composed with a non-geometric isomorphism between the
fundamental group of the pair of pants and that of the once-punctured
torus)}, while some others have nondiscrete image.
These representations
\maxime{behave differently from the perspective of the corresponding
actions of the free group on $\Hn{2}$; they also give rise to
regions of the representation spaces where the action
of the modular group has very different dynamics (see \cite{goldmanModularGroupAction2003}). Still, Theorem~\ref{theoremintro}
asserts that these representations
are equally geometrized by singular de Sitter structures.}

\par
Note finally that singular de Sitter structures exist on any closed surface
(see \cite{mion-moutonRigiditySingularDeSitter2024}, Section 4),
and that de Sitter structures on tori with $n$ punctures have
interesting dynamical applications,
see~\cite{ghazouaniSymplecticStructureRenormalization2022}.
Thus, it would be interesting to determine which representations
on these surfaces can be geometrized by singular de Sitter structures.

\subsection*{Organization of the paper}
Ater a short overview of relevant preliminaries
in section \ref{section-deSittertori},
we separate the proof of Theorem
\ref{theoremintro} in two parts.
The first part in section \ref{section-affirmation1}
uses only hyperbolic geometry.
The second part in section \ref{section-affirmation2}
uses de Sitter geometry.

\subsection*{AI Declaration}
No AI tools were used at any point during the course of this work.

\section{Preliminaries}
\label{section-deSittertori}
\subsection{$\PSL{2}$-characters}
\label{subsection-charactervariety}
A pair $ u,v \in \pi_1(\Tz) $
is a \emph{basis} if
they generate freely
$ \pi_1(\Tz) $.
All the bases are obtained from a given one
by applying the following transformations:
\begin{align*}
	(u,v) \mapsto
	(v,u),
	(u, v^{-1}),
	(u, vu),
	(uv, v)
	,
\end{align*}
see for example \cite[Prop. I.4.1]{lyndonCombinatorialGroupTheory2001} 
We denote by
$ \mathrm{Hom}
(\pi_1(\Tz),
\PSL{2})$
the set of representations from 
the fundamental group of
$ \Tz $
to
$ \PSL{2} $.
Fixing a basis
$ (a,b) $,
$ \mathrm{Hom}
(\pi_1(\Tz),
\PSL{2})$
is identified with
$ \PSL{2} \times \PSL{2} $ 
by the map
\begin{equation*}
	\rho \mapsto \left( \rho(a), \rho(b) \right),
\end{equation*}
thanks to the freeness of the group.

The group $ \PSL{2} $ acts on representations by conjugacy,
and a conjugacy class $ \bar{\rho} $
of representations is called a \emph{character}.
We henceforth fix $\theta>0$
and will work with characters $ \rho $ such that
$ \kappa(\rho) = 2 \cosh \theta $ throughout this text; their
set will be denoted by $\chi_\theta(\Tn{2}\setminus\{\zero\},\PSL{2})$.

\subsection{de Sitter space}
\label{subsection-deSitterspace}
Let 
$\R^{1,2}=(\R^3,q_{1,2})$
be the three-dimensional \emph{Minkowski space},
equipped with the Lorentzian quadratic form
$q_{1,2}(x,y,z)=x^2+y^2-z^2$.
A vector $u\in\R^{1,2}$ is 
said \emph{spacelike} if $q_{1,2}(u)>0$,
\emph{timelike} if $q_{1,2}(u)<0$
and \emph{lightlike} if $q_{1,2}(u)=0$.
The lines of $\R^{1,2}$ are 
named in the same way.
The connected component of
$(0,0,1)$ (respectively $(0,0,-1)$)
in the timelike cone of $\R^{1,2}$
is called the \emph{future} 
(resp. \emph{past}) timelike cone.

\subsubsection{De Sitter space
and orientations}
\label{subsubsection-deSitterspacefoliations}
The two-dimensional \emph{de Sitter space}
is the quadric
\begin{equation*}
\label{equation-deSitter}
 \dS\coloneqq
 \{d\in\mathbf{P}^+(\R^{1,2})\text{~spacelike}\}
 \subset\mathbf{P}^+(\R^{1,2})
\end{equation*}
in the space 
$\mathbf{P}^+(\R^{1,2})\cong\Sn{2}$ of half-lines
of $\R^{1,2}$.
It is equipped with the \emph{Lorentzian metric}
$\mudS$ induced by the restriction
of $q_{1,2}$, 
which
has constant curvature $1$.
The de Sitter space
$\dS$ is thus the Lorentzian analog of
the \emph{hyperboloid model}
\begin{equation*}
 \label{equation-H2}
 \Hn{2}\coloneqq
 \{d\in\mathbf{P}^+(\R^{1,2})\text{~timelike future}\}
 \subset\mathbf{P}^+(\R^{1,2})
\end{equation*}
of the
hyperbolic plane.\footnote{\label{footnote-courburedS}If $g$ is a Lorentzian metric 
of constant curvature
$1$ on a surface, then $-g$
is a Lorentzian metric
of constant curvature $-1$.
There are therefore \emph{only two} local
constant curvature
Lorentzian geometries in dimension $2$
(up to anti-isometries and scaling by a constant
factor):
the linear model of curvature zero
(the Minkowski plane $\R^{1,1}$),
and the model of non-zero curvature
(the de Sitter space $\dS$).}
The tangent space to $q\in\dS$
is the orthogonal plane
$q^\perp\subset\R^{1,2}$,
of Lorentzian signature
for $q_{1,2}$.
This defines on $\dS$
a \emph{time-orientation} defined
by future and past timelike vectors
of $\R^{1,2}$.
We will also use 
on $\dS$ the \emph{space-orientation}
described in Figure 
\ref{figure-definitionXsingulartheta},
compatible with its time-orientation 
and with its orientation induced by
the usual one of $\R^3$
(with the exterior normal rule).
\par The stabilizer of $q_{1,2}$
in $\GL{3}$ is denoted by
$\Biorth{1}{2}$
and is the group of isometries
of $\dS$.
Its connected component of the identity,
denoted by
$\Bisozero{1}{2}$,
is the subgroup of orientation-preserving isometries of $\dS$
(and of $\Hn{2}$)
preserving also its
time-orientation.
It is isomorphic to
$\PSL{2}$, and both groups
will frequently be identified.

\subsubsection{Lightlike foliations and
identification with the space
of oriented geodesics of $\Hn{2}$}
\label{subsubsection-spaceorientedgeodesics}
The \emph{lightlike foliations} 
of $\dS$ are the 
two foliations 
tangent to 
its two lightlike line fields.
They are 
named $\mathcal{F}_{\alpha/\beta}$
and oriented
compatibly with $\dS$
as indicated in 
Figure \ref{figure-definitionXsingulartheta}.
Let
\begin{equation*}
\label{equation-bordinfinidS}
 \partial_\infty^\pm\dS\coloneqq
 \{d\in\mathbf{P}^+(\R^{1,2})\text{~lightlike
 future/past}\}
 \subset\mathbf{P}^+(\R^{1,2})
\end{equation*}
denote the
\emph{future} (resp. past) \emph{boundary
of $\dS$ at infinity},
oriented 
as the boundary of $\dS$.
Any $p\in\dS$ is contained in
a unique $\alpha$ (respectively $\beta$) lightlike
geodesic of $\dS$,
having a past limit point
$p_\alpha^\infty\in\partial_\infty^+\dS$
(resp. a future limit point
$p_\beta^\infty\in\partial_\infty^+\dS$).
This defines two
$\Bisozero{1}{2}$-equivariant
projections
$\pi_{\alpha/\beta}\colon
p\in\dS\mapsto
p_{\alpha/\beta}^\infty\in\partial_\infty^+\dS$
whose fibers are the $\alpha$
(respectively $\beta$)
lightlike geodesics of $\dS$.
Since $p_\alpha^\infty\neq p_\beta^\infty$,
they combine into an
$\Bisozero{1}{2}$-equivariant map
\begin{equation}
\label{equation-identificationespacegeodesiquesH2}
 \pi_\alpha\times\pi_\beta
 \colon\dS\to
 (\partial_\infty^+\dS)^{(2)}
 \coloneqq(\partial_\infty^+\dS)^2
\setminus\enstq{(p,p)}{p\in\partial_\infty^+\dS}
\end{equation}
which is a bijection.
Since $\partial_\infty^+\dS$ is also the boundary
of $\Hn{2}$,
$(\partial_\infty^+\dS)^{(2)}$ 
identifies with
the space $\mathcal{G}\Hn{2}$ of oriented geodesics of $\Hn{2}$,
$\gamma\in\mathcal{G}\Hn{2}$ being associated
to its past and future limit points
$(\gamma_-,\gamma_+)\in(\partial_\infty^+\dS)^{(2)}$.
We thus obtain an 
$\Bisozero{1}{2}$-equivariant
identification $\iota$
of $\dS$ with $\mathcal{G}\Hn{2}$.
Note that for $p\in\dS$, 
the geodesic $\iota(p)$ 
is the trace in $\Hn{2}$ of the timelike plane $p^\perp\subset\R^{1,2}$
orthogonal to $p$,
oriented in our conventions
from $p^\infty_\alpha$ to $p^\infty_\beta$.\footnote{Which is 
the opposite of the orientation given by the usual
right-hand grip rule of magnetic fields.}

\subsection{Singular de Sitter tori}
\label{subsection-singulardeSittertori}
We introduce
singular de Sitter tori 
through a hands-on approach,
and refer to
\cite[\S 3 and \S 4]{mion-moutonRigiditySingularDeSitter2024}
for more details and 
proofs of the claims below.

\subsubsection{$\dS$-surfaces and holonomy}
\label{subsubsection-dSsurfaces}
The primary objects of study of this text
are $\dS$-surfaces,
which are to the de Sitter space
$\dS$ what hyperbolic surfaces are to
the hyperbolic plane $\Hn{2}$.
More precisely, a \emph{$\dS$-surface}
is a surface $S$
endowed with a (maximal)
atlas of charts 
(called \emph{$\dS$-charts})
with values in $\dS$
whose transition maps are restrictions
of isometries in $\Bisozero{1}{2}$.
Equivalently,
$\dS$-surfaces are the orientable and time-orientable
Lorentzian surfaces
which are locally isometric to $\dS$
(\emph{i.e.}
of constant sectional
curvature $1$).
\par The relation between
the relative character varieties
introduced in Paragraph
\ref{subsection-charactervariety}
and de Sitter surfaces is given by
the notion of \emph{holonomy morphism}
\begin{equation*}
 \label{equation-holonomy}
 \hol\colon\piun{S}\to\Bisozero{1}{2}
\end{equation*}
of a $\dS$-surface $S$.
This morphism is described by lifting the $\dS$-structure
of $S$ to its universal cover $\tilde{S}$,
and by noting that $\piun{S}$ acts on
$\tilde{S}$ by isometries.
One can show
the existence of
a \emph{developing map}
$\delta\colon\tilde{S}\to\dS$,
restricting to $\dS$-charts
on any sufficiently small subset.
Through this map, the
action of any $\gamma\in\piun{S}$ translates now as
an isometry
$\hol(\gamma)\in\Bisozero{1}{2}$.
In other words:
$\delta$ is $\hol$-equivariant.

\subsubsection{Geodesics of the de Sitter space}
\label{subsubsection-geodesicsprojectivedS}
The hyperboloid model $\Hn{2}$
of the hyperbolic plane is known to be
\emph{projective} in the sense
that geodesics are the traces within 
$\Hn{2}$ of projective lines of 
$\mathbf{P}^+(\R^{1,2})$.
The same is true for the de Sitter space
$\dS$:
\emph{geodesics} of $\dS$
are the connected components of
projective lines intersected with $\dS$.
The projection in $\mathbf{P}^+(\R^{1,2})$ 
of planes of $\R^{1,2}$
of Lorentzian signature
(respectively containing a unique lightlike line)
intersect with $\dS$
in two timelike
(resp.  lightlike) geodesics,
while Euclidean planes project
into spacelike geodesics of $\dS$
(which are thus circles).

\subsubsection{Singular $\dS$-tori
and class A structures}
\label{subsubsection-singulardeSitterclassA}
\begin{figure}[h]
	\begin{center}
		\def\svgwidth{0.65 \columnwidth}
			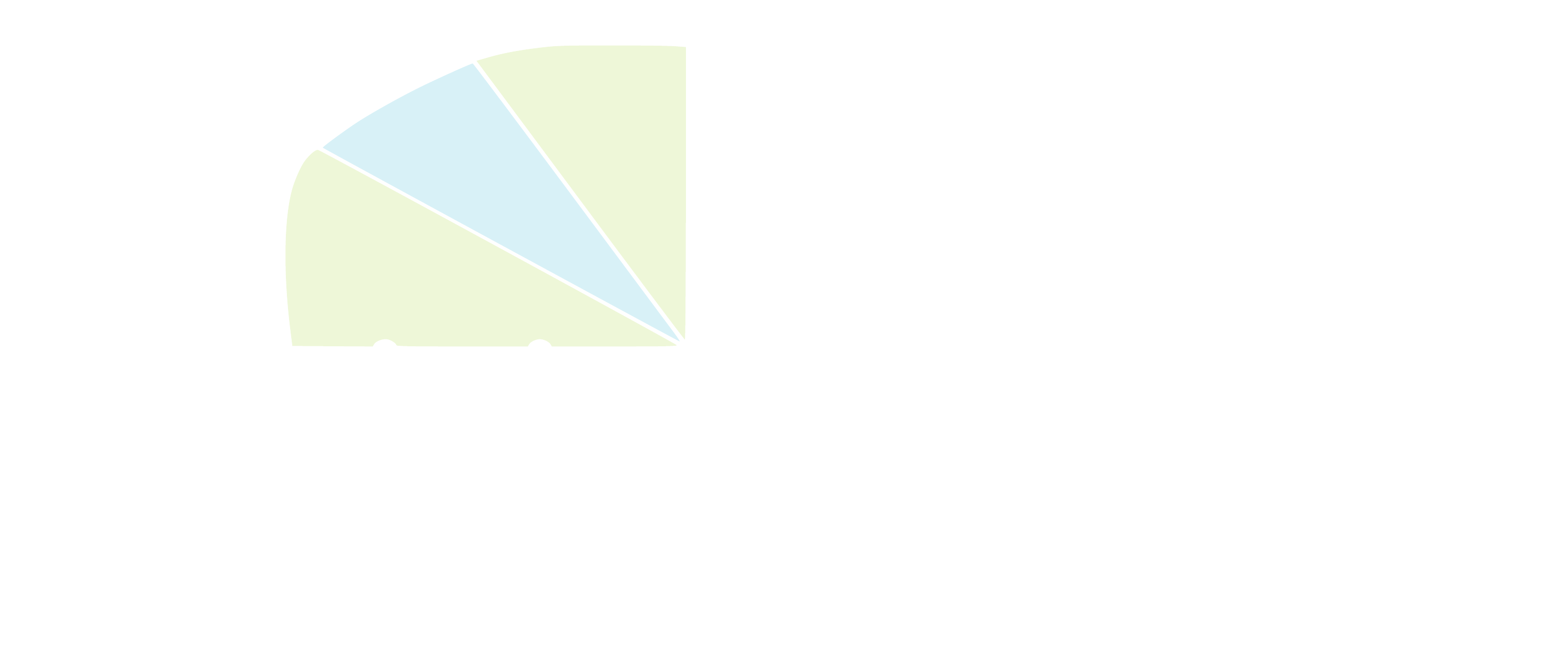
	\end{center}
	\caption{Standard de Sitter singularity
	of angle $\theta$.}
			\label{figure-definitionXsingulartheta}
\end{figure}

The singularities considered
in this text were
originally introduced in 
\cite[p.160]{barbot_collisions_2011}
at the local level,
and are the exact analog 
of classical Riemannian conical
singularities
in the de Sitter setting.
A \emph{standard singularity 
of angle $\theta>0$}
is obtained by removing
a timelike sector 
$D_\theta$
of angle $\theta$
from the neighbourhood
of a point $\odS$ in $\dS$,
and by gluing its 
timelike geodesic boundary components
$\gamma$
and $a^\theta(\gamma)$
by the unique appropriate isometry
$a^\theta$ in the stabilizer of $\odS$.
The \emph{Lorentzian angle} $\theta$ of the sector
will be 
geometrically
defined 
in Paragraph
\ref{subsubsection-Lorentzianangles}
below.
The construction of a
standard singularity
is illustrated
in Figure
\ref{figure-definitionXsingulartheta},
and we refer to 
\cite[\S 3.1]{mion-moutonRigiditySingularDeSitter2024}
for more details and other descriptions.
An important remark
is that the 
holonomy 
of a peripheral closed curve $c$
around a singularity of angle $\theta$
is equal to $a^\theta$.

\par A \emph{$\dS$-torus $T$ with singularities
$(x_1,\dots,x_n)$}
is the data of a $\dS$-structure
on $T\setminus\{x_1,\dots,x_n\}$,
of which the points $x_i$ 
are standard singularities.
The lightlike foliations of $\dS$
induce on $T\setminus\{x_1,\dots,x_n\}$
a pair of foliations, which
extend on 
the torus $T$ to two transverse
topological
\emph{lightlike foliations 
 $(\Falpha^T,\Fbeta^T)$ of $T$}.
\par The 
\emph{projective asymptotic cycle}
of $\mathcal{F}_{\alpha/\beta}^T$,
introduced
by
Schwartzman in
\cite{schwartzmanAsymptoticCycles1957},
is a line
$A(\mathcal{F}_{\alpha/\beta}^T)$
in the homology
$\Homologie{1}{\R}{T}$
which describes some of the dynamical
properties of the foliation
$\mathcal{F}_{\alpha/\beta}^T$:
it is a global version
of the rotation number of
the first-return map of 
$\mathcal{F}_{\alpha/\beta}^T$
on a closed transversal.
We refer for instance to
\cite{yanoAsymptoticCyclesTwodimensional1985,
aransonClassificationSupertransitive2Webs2003}
or
\cite[\S 5.2]{
mion-moutonRigiditySingularDeSitter2024}
for more details on this notion.
In this text, we study
the following specific class
of singular de Sitter tori.
\begin{definition}
    \label{definition-classA}
A \emph{singular de Sitter torus} $T$
is called \emph{class A}
if its projective asymptotic cycles
are distinct:
$A(\mathcal{F}^T_{\alpha})
\neq A(\mathcal{F}^T_{\beta})$.
\end{definition}
The following description
of class A de Sitter tori,
proved in 
\cite[Lemma A.7 p.61]{
mion-moutonRigiditySingularDeSitter2024},
may be more familiar to the reader.
\begin{lemma}[{\cite[Lemma A.7 p.61]{
mion-moutonRigiditySingularDeSitter2024}}]
A singular de Sitter torus $T$
is \emph{not} class A
if and only if
its each of its lightlike foliations
$\mathcal{F}_\alpha^T$ 
respectively $\mathcal{F}_\beta^T$
admits
a closed leaf
$F_\alpha$, resp. $F_\beta$,
such that $F_\alpha$ and $F_\beta$
are freely homotopic up to orientation.
\end{lemma}
\par A Lorentzian 
analog of the
Gau{\ss}-Bonnet formula
shows that
if a de Sitter structure $\m$ on
$\Tn{2}$ has a unique singularity at $\zero$,
then the angle 
of $\zero$
equals the area 
$\theta>0$
of $\m$
\cite[Proposition 3.28]{mion-moutonRigiditySingularDeSitter2024}.
After identification of 
$\Bisozero{1}{2}$ with $\PSL{2}$,
the conjugacy class of the holonomy
of $\m$
can be checked to belong to 
$\chi_\theta(\Tn{2}\setminus\{\zero\},\PSL{2})$
\cite[\S 4]{mion-moutonRigiditySingularDeSitter2024}.
This relation
between relative character varieties
and singular de Sitter structures
is the motivation of this note.

\subsubsection{Examples: singular $\dS$-tori
as identification spaces of polygons
with timelike geodesic boundary}
\label{subsubsection-exemplestoresdS}
Let $\mathcal{P}$ be a
polygon of $\dS$
of area $\theta>0$ and
whose boundary
is formed of four timelike geodesic
edges,
illustrated in Figure
\ref{figure-symmetryq}.
If opposite edges have equal lengths,
there exists 
a unique pair
$(A,B)$ of isometries
pairing those sides
(because $\Bisozero{1}{2}$
acts simply transitively
on timelike segments
of a given length).
The quotient of
$\mathcal{P}$ by these isometric
identifications is
a 
$\dS$-torus $T$ outside
of the projection 
$p$ of the vertices
(see for instance 
\cite[Lemma 4.3.(1) p.17]
{mion-moutonRigidityTimelikeMarked2026}
for a 
related construction).
The potential singularity $p$
must be an actual singularity 
of $T$
by Gau{\ss}-Bonnet
formula,
hence the unique one.
As we will see
in Fact
\ref{fact-quotientisclassA},
the singular de Sitter torus
$T$ is moreover class A.
All 
the de Sitter tori considered
in this note
are obtained in this 
way.
\par Denoting by $a$
and $b$
the homotopy classes of
closed curves of $T\setminus\{p\}$
defined by arcs 
in the interior of $\mathcal{P}$
joining the corresponding
edges,
the holonomy $\rho$ of $T$
is given by
\begin{equation*}
  \rho(a)=A
  \text{~and~}
  \rho(b)=B.
\end{equation*}
The holonomy of a small peripheral closed
curve around the singularity $p$
of $T$ is thus equal to the commutator
$BA^{-1}B^{-1}A$,
that can be checked to be
a hyperbolic element of translation
length $\theta$.
More precisely,
one can show that the holonomy
of $T$ belongs
to $\chi_\theta(\Tn{2}\setminus\{\zero\},\PSL{2})$.

\section{A first reduction}
\label{section-affirmation1}
In this section we establish,
by elementary geometric arguments in the hyperbolic plane,
that any non-dihedral representation can be put into
the following convenient form.

\begin{lemma}\label{lemma-affirmation1}
	Let $\rho\in\chi_\theta(\Tn{2}\setminus\{\zero\},\PSL{2})$ 
	be non-dihedral.
	Then,
	there exists a free basis
	$(\azero,\bzero)$
	of $\piun{\Tn{2}\setminus\{\zero\}}$
	such that
	$A\coloneqq\rho(\azero)$ and $B\coloneqq\rho(\bzero)$
	satisfy the following:
	\begin{itemize}
		\item $A\in\PSL{2}$ is a hyperbolic element,
		\item the non-oriented
			axes
			$\axisH{A}$ and $\axisH{B^{-1}AB}$
			of $A$ and $B^{-1}AB$
			are distinct and
			meet in $\Hn{2}$.
	\end{itemize}
\end{lemma}

We will use the following lemma,
whose proof we postpone to the end of the section.

\begin{lemma}\label{lem:simple_hyp}
	Let $\rho\in\chi_\theta(\Tn{2}\setminus\{\zero\},\PSL{2})$.
	Then there exists a simple curve
	$ \azero \in \piun{\Tn{2}\setminus\{\zero\}}$
	such that
	$ \rho(\azero) $ is hyperbolic.
\end{lemma}

\begin{proof}[Proof of Lemma \ref{lemma-affirmation1}, assuming Lemma \ref{lem:simple_hyp}]
	By Lemma \ref{lem:simple_hyp},
	we can
	assume that
	$ A $ is hyperbolic.
	First note that the 
	(non-oriented) 
	axes 
	of $A$ and $B^{-1}AB$
	are distinct
	since $\rho$
	is non-dihedral.
	Let
	$(\azero,\bzero)$
	be a basis and define
	$A\coloneqq\rho(\azero)$ and $B\coloneqq\rho(\bzero)$.
	Remark that if $ B $ is hyperbolic,
	the axes of $ A $ and $ B $ do not intersect
	(even at infinity)
	for otherwise the trace $ \tr \left[ A,B \right] $
	would be $\le 2 $.

	Recall the following elementary fact.
	Denoting by
	$ R_L $
	the reflection through a geodesic
	$ L $,
	any orientation-preserving isometry
	$ A $ 
	of $ \Hn{2} $
	can be written as a product of two reflections:
	$ A = R_{L_2} \cdot R_{L_1} $.
	The isometry $ A $ is hyperbolic, parabolic or elliptic
	if $ L_1 $ and $ L_2 $ do not intersect,
	intersect at infinity
	or intersect in $ \Hn{2} $,
	see Figure~\ref{fig:product}.
	Moreover we can choose
	$ L_1 $ to be any geodesic
	which is
	perpendicular to the axis of $ A $
	if $ A $ is hyperbolic,
	or going through the center of $ A $
	if $ A $ is parabolic or elliptic.
	The second geodesic $ L_2 $ is then uniquely
	determined by $ L_1 $.

	\begin{figure}[h]
		\centering
		\subfloat{	
			\includegraphics[scale=0.25]{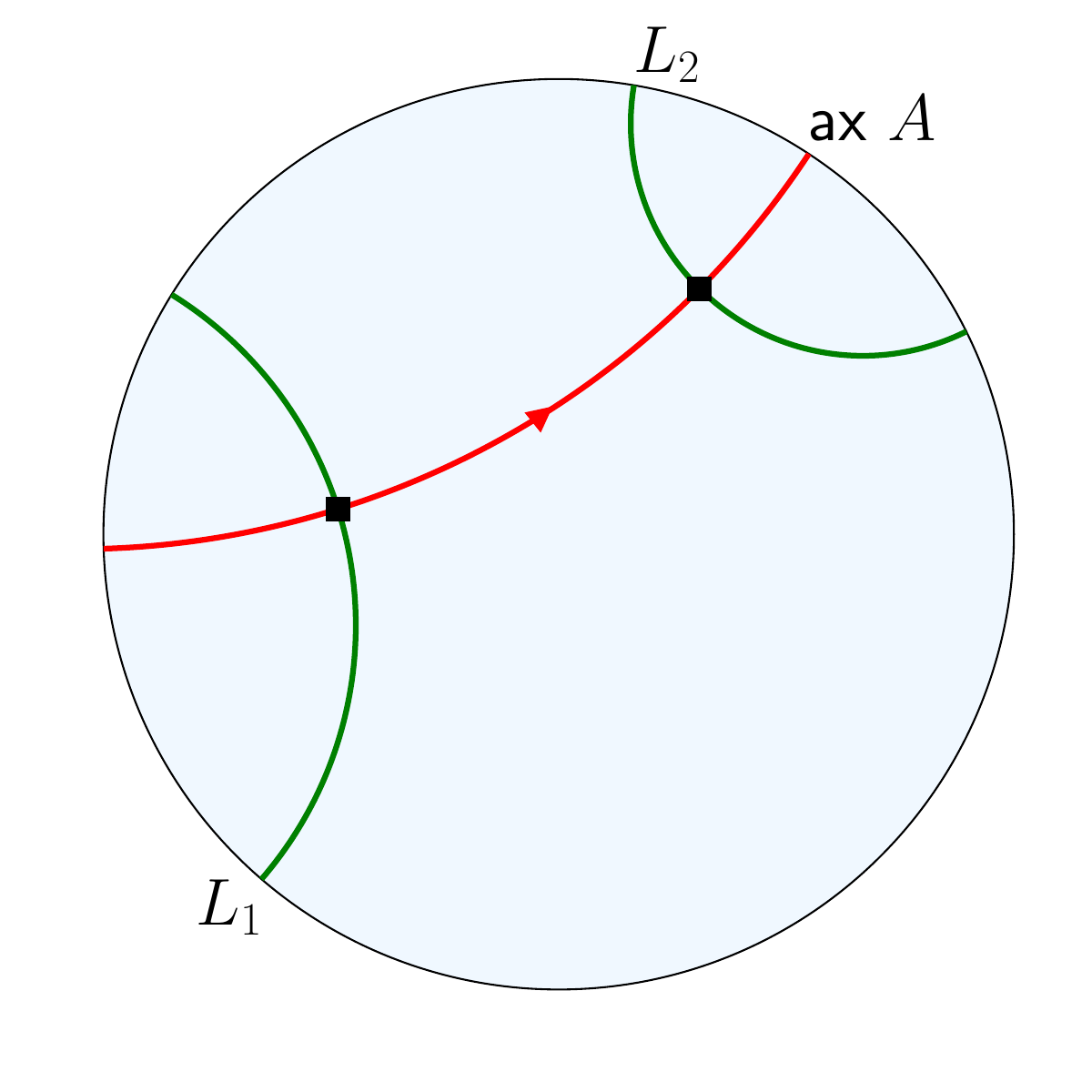}
		}
		\subfloat{	
			\includegraphics[scale=0.25]{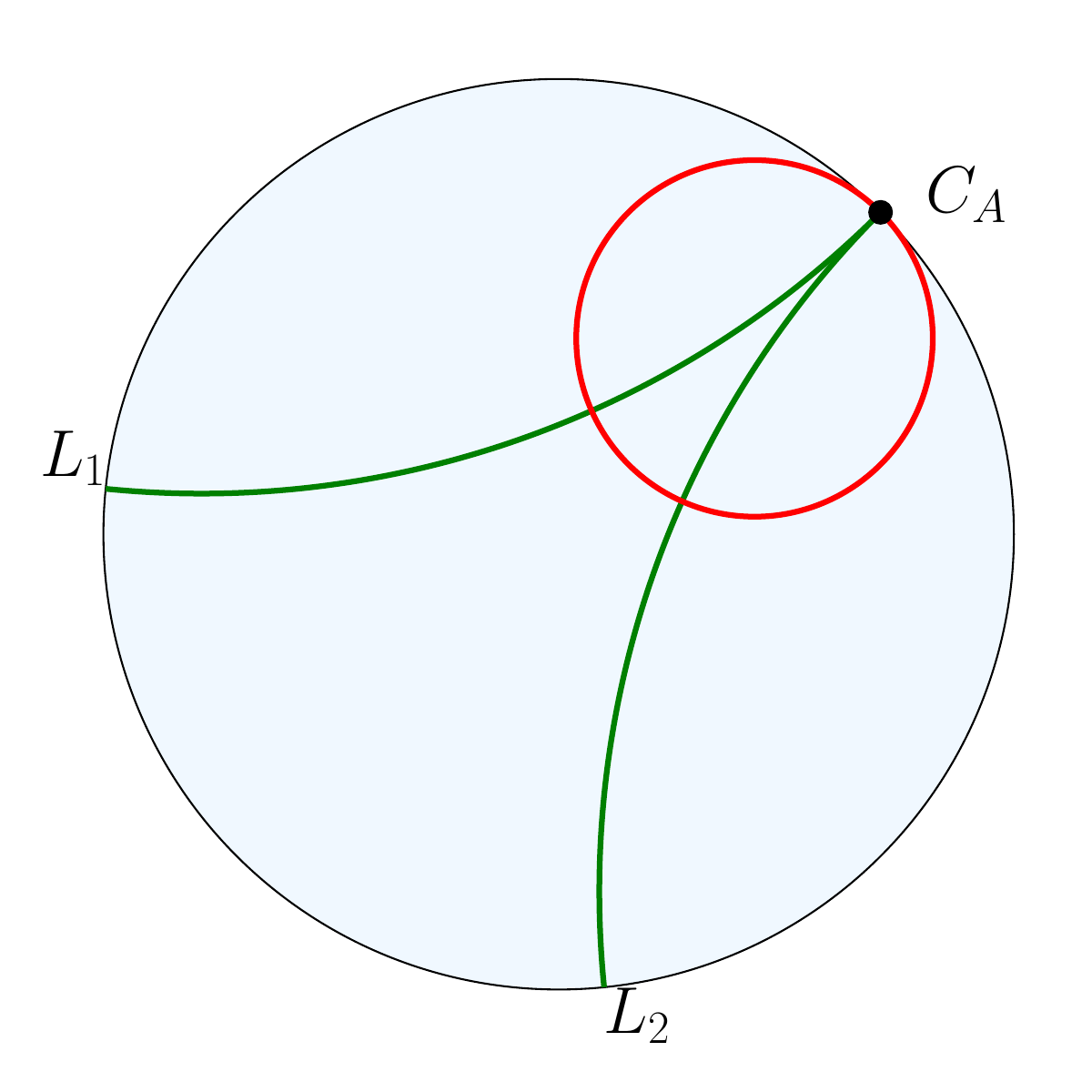}
		}
		\subfloat{	
			\includegraphics[scale=0.25]{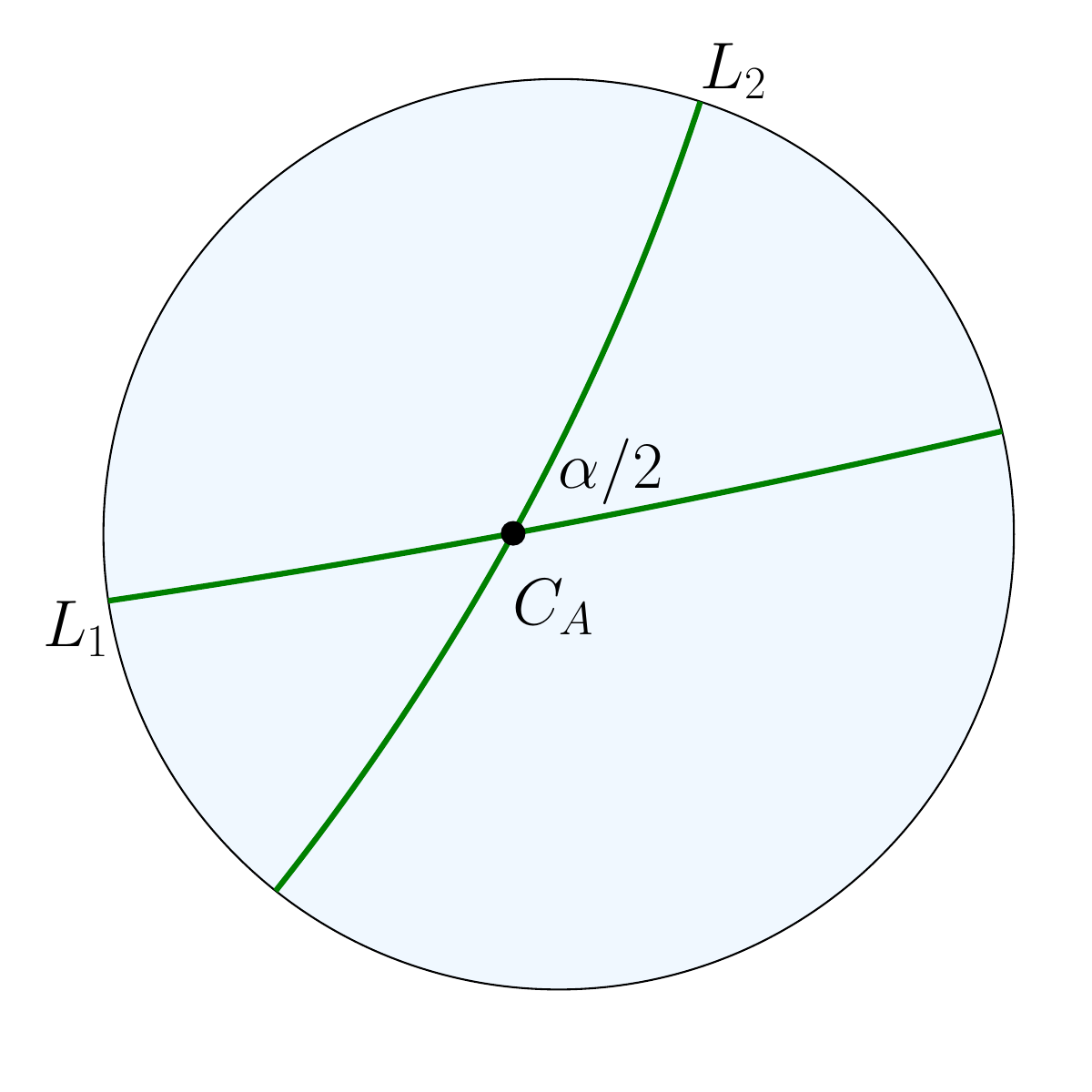}
		}
		\caption{Products of reflections}
		\label{fig:product}
	\end{figure}

	To establish that
	$ \axisH{A} $
	and
	$ \axisH{B A B^{-1}} =  B \axisH{A} $
	intersect,
	we use the following criterion.
	Let $ L_2 $ be the geodesic
	perpendicular to
	$ \axisH{A} $
	and
	either
	perpendicular to the axis of $ B $
	if $ B $ is hyperbolic
	(recall that their axes do not intersect
	in that case),
	or
	going through the center of $ B $
	if $ B $ is elliptic or parabolic
	(if $ B $ is parabolic,
	the center of $ B $ is not an endpoint
	of the axis of $ A $,
	for otherwise $ \tr \left[ A,B \right] $
	would be 2).
	Let $ L_1 $ be the geodesic such that
	$ B $ is equal to $ R_{L_1} R_{L_2} $.
	Then
	$ \axisH{A} $
	and
	$ B \axisH{A} $
	intersect
	if and only if
	$ \axisH{A} $
	intersects $ L_1 $,
	see Figure~\ref{fig:criterion}.

	Indeed,
	remark that
	$ B \axisH{A}
	=
	R_{L_1} R_{L_2} \axisH{A}
	=
	R_{L_1} \axisH{A} $,
	because $ L_2 $ is perpendicular to
	$ \axisH{A} $.
	Now,
	$ \axisH{A} $
	intersects its image
	by the reflection through $ L_1 $
	if and only if it intersects
	$ L_1 $.
	If $ L_1' $ is the geodesic
	such that
	$ B = R_{L_2} R_{L_1'}  $
	(that is,
	the image of $ L_1 $
	by $ R_{L_2}  $)
	then the same criterion holds,
	as 
	$ \axisH{A} $
	intersects $ L_1 $
	if and only if it
	intersects $ L_1' $.

	\begin{figure}[h]
		\centering
		\subfloat{
			\includegraphics[scale=0.3]{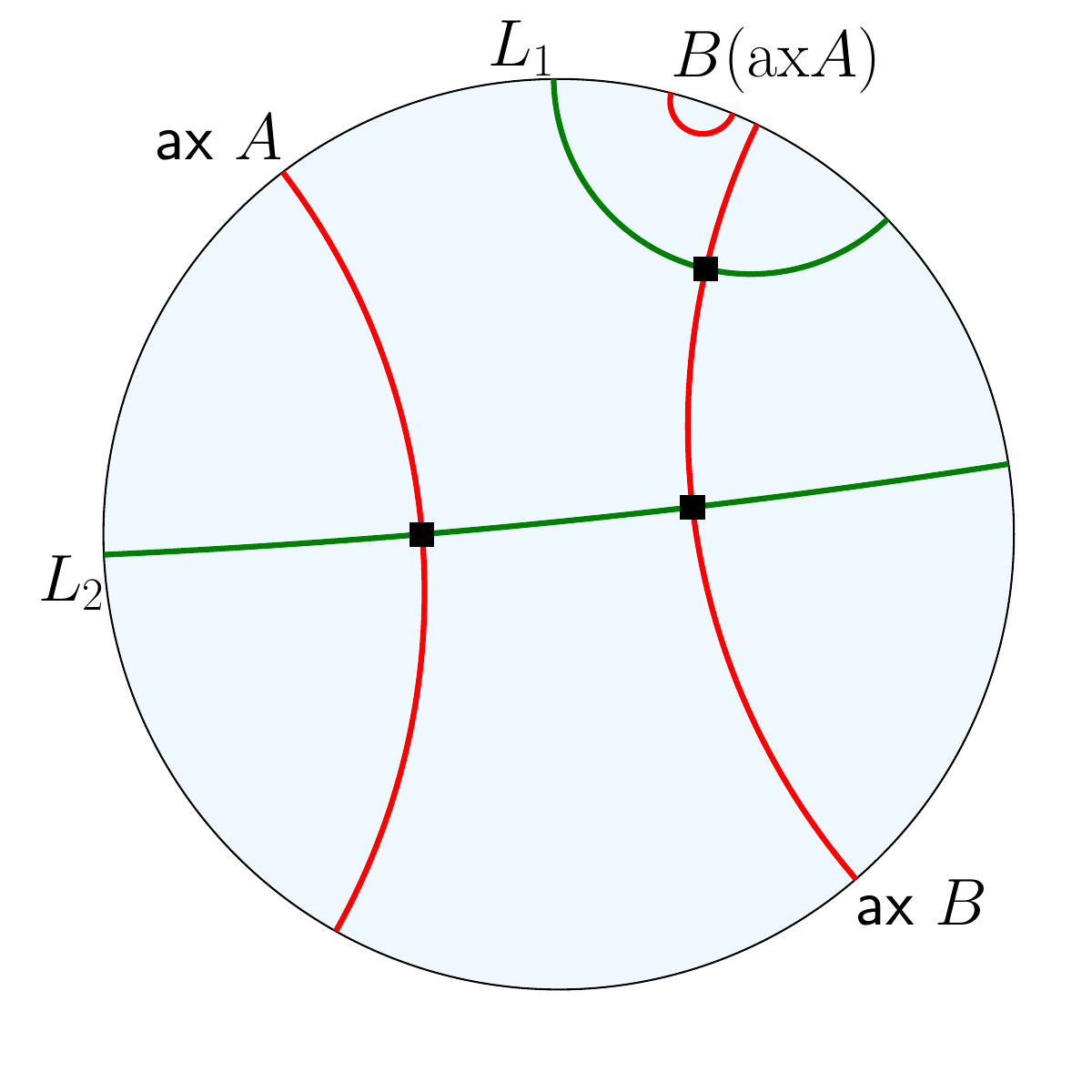}
		}
		\subfloat{
			\includegraphics[scale=0.3]{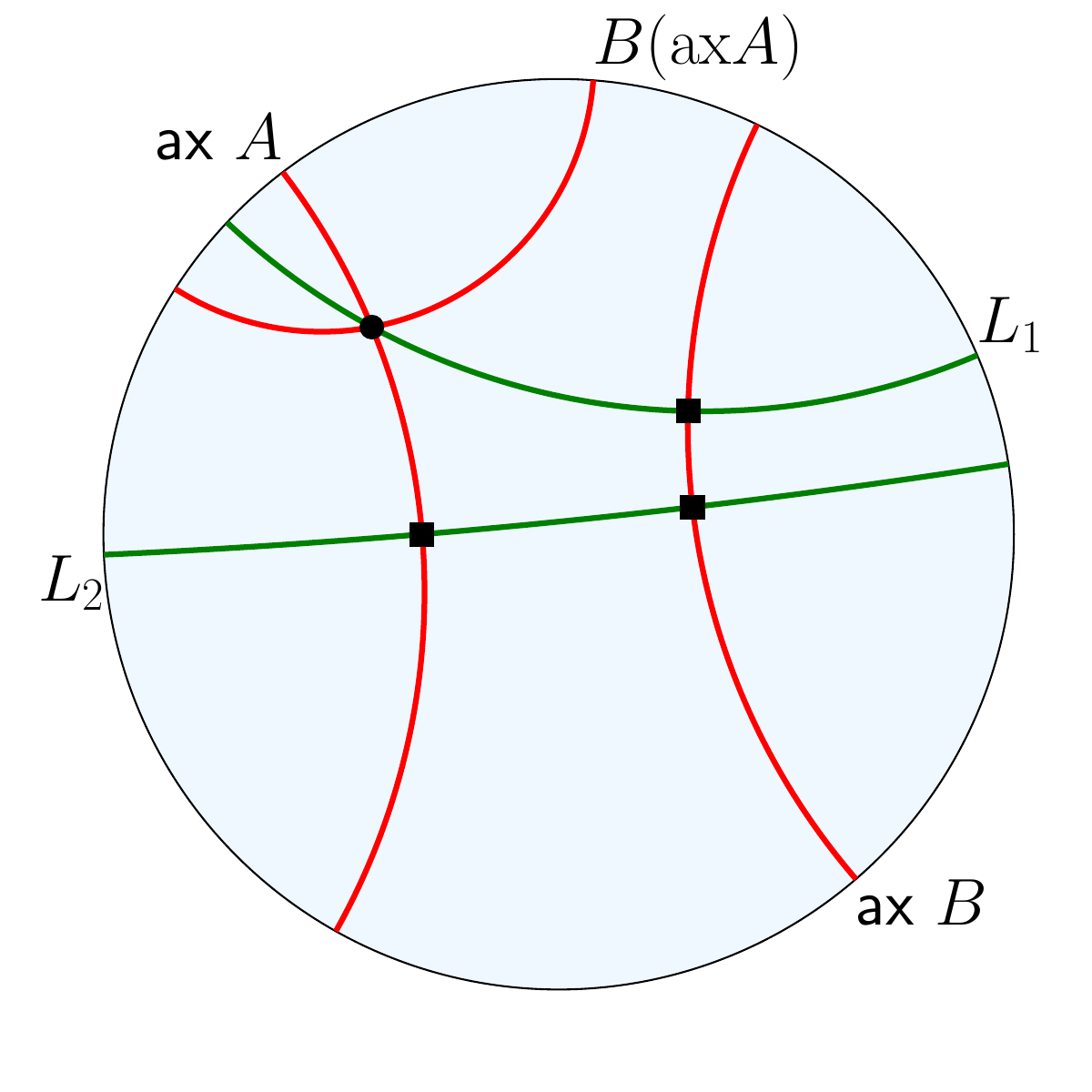}
		}
		\caption{Both cases of the criterion, when $ B $ is hyperbolic }
		\label{fig:criterion}
	\end{figure}

	We consider separately the different
	possible cases for $ B $.

	\emph{Case 1: $B$ is hyperbolic.}
	In that case the axes of $ A $ and $ B $
	do not intersect.
	We write
	$ A $ and $ B $ as a product of two reflections
	$ A = R_{L_1} R_{L_2} $
	and
	$ B = R_{L_2} R_{L_3} $,
	where $ L_2 $ is the common perpendicular
	to the axes of $ A $ and $ B $.
	Up to replacing $ B $ by $ B^{-1} $,
	we can assume that
	$ L_1 $ and $ L_3 $ 
	are not on the same side of $ L_2 $.
	We can also assume that
	$ L_1 $ does not intersect the axis of $ B $
	and that
	$ L_3 $ does not intersect the axis of $ A $,
	for otherwise, applying the criterion,
	$ A $ and $ B $ satisfy the
	required properties,
	up to exchanging $ A $ and $ B $.
	The configuration is depicted in
	Figure~\ref{fig:HH1}.
	The composition
	$ B' = AB $
	is equal to
	$ R_{L_1} R_{L_3} $,
	and $ B' $ is an hyperbolic isometry
	whose axis is the common perpendicular
	to $ L_1 $ and $ L_3 $.
	As $ L_1 $ and $ L_3 $ are on different sides
	of $ L_2 $,
	the axis of $ B' $ intersects
	$ L_2 $.
	Applying the criterion to the pair
	$ (A, B') $,
	we see that
	$ A (\axisH{B'}) $
	intersects
	$ \axisH{B'} $.
	Indeed, 
	the common perpendicular
	of the axes of $ A $ and $ B' $
	is $ L_1 $,
	$ A = R_{L_1} R_{L_2} $,
	and the axis of $ B' $
	intersect $ L_2 $.
	This means that the basis
	$ (\azero \bzero, \azero) $ 
	satisfies the requirement of the Lemma.
	The case where $ B $ is parabolic
	can be treated by the same exact argument.

	\begin{figure}[h]
		\centering
		\subfloat{
			\includegraphics[scale=0.3]{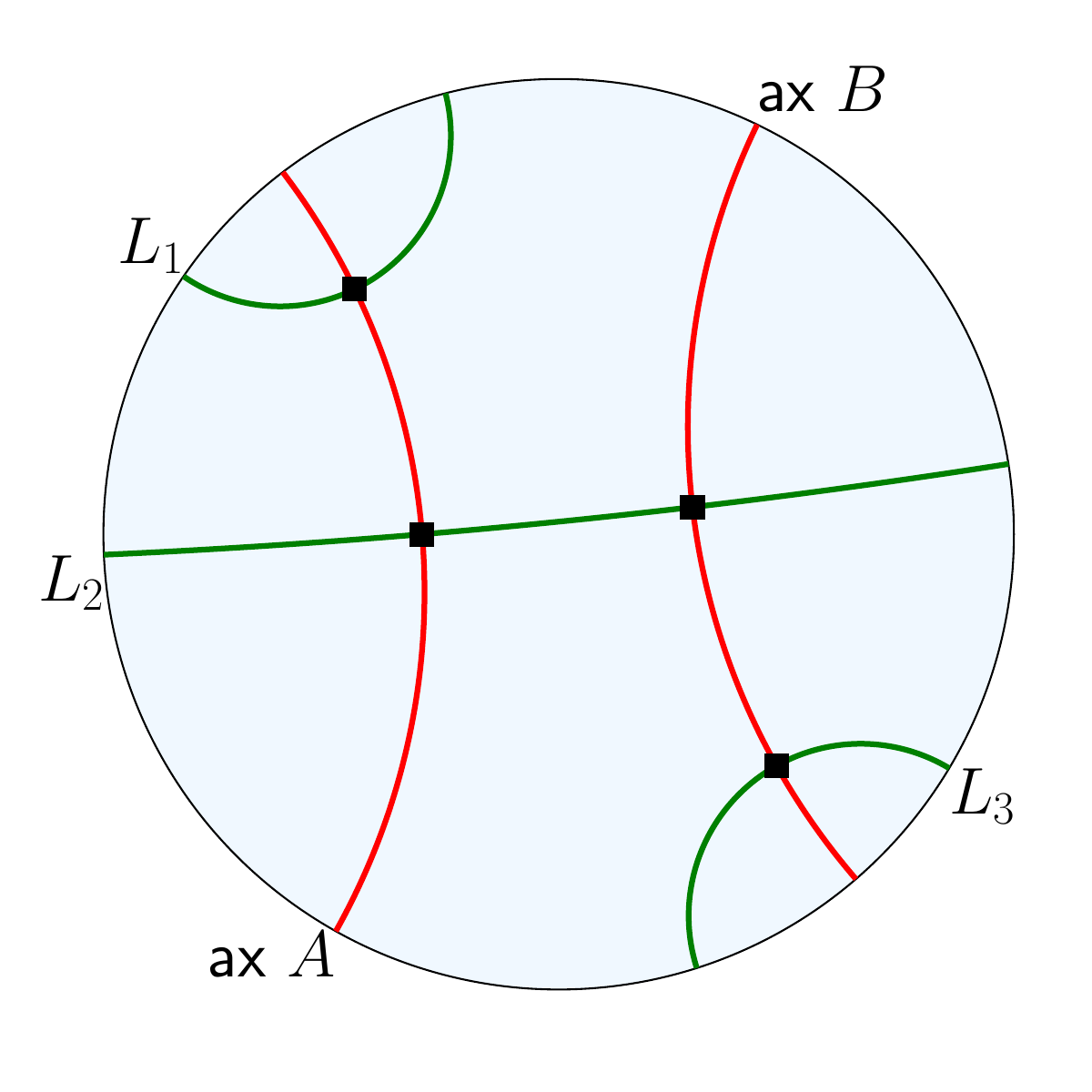}
		}
		\subfloat{
			\includegraphics[scale=0.3]{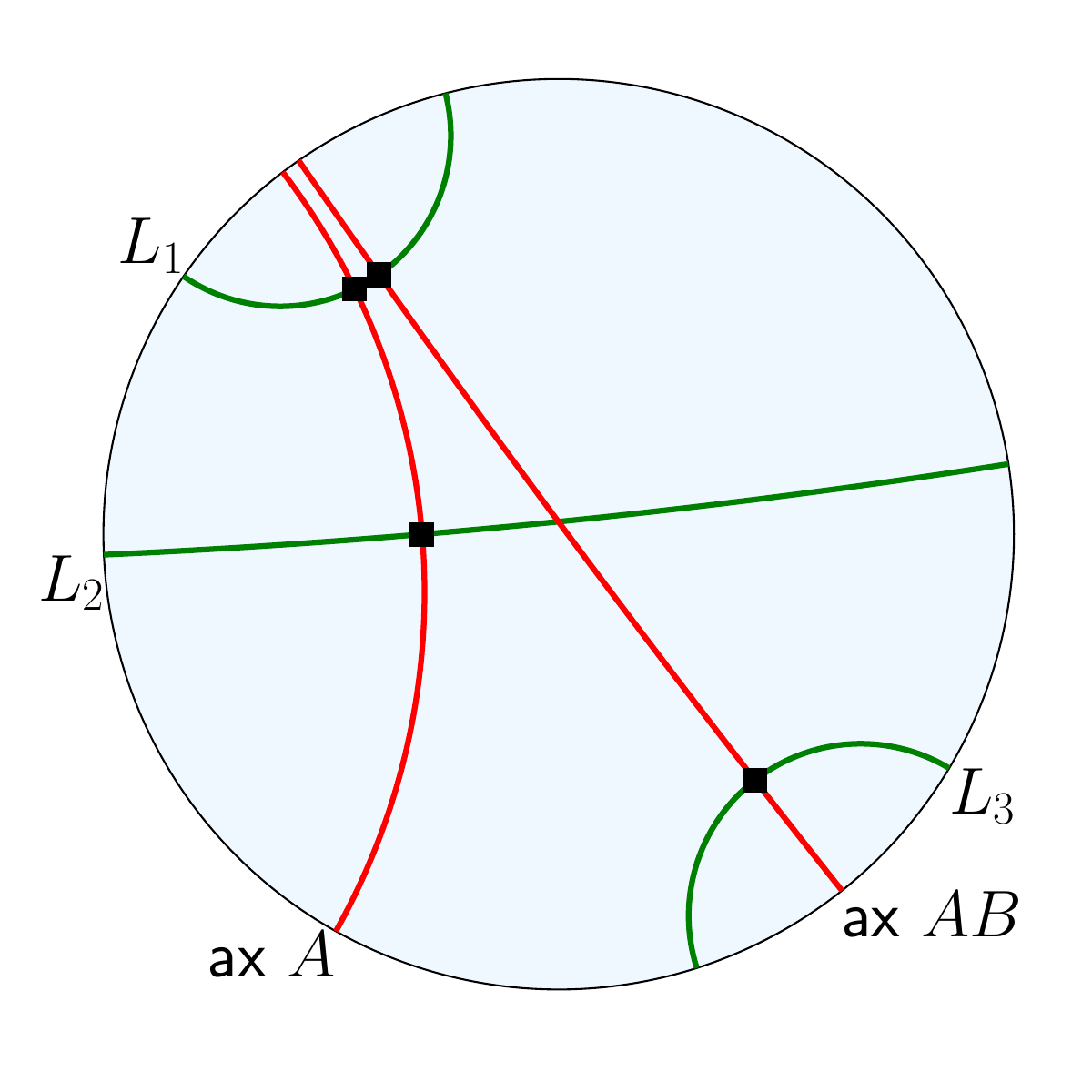}
		}
		\caption{Case $ A $ and $ B $ hyperbolic }
		\label{fig:HH1}
	\end{figure}

	\emph{Case 2: $	B $ is elliptic.}
	If the center $C_B$
	of $ B $ belongs to the axis of $ A $,
	then $ B( \axisH{A} ) $ intersects $ \axisH{A} $
	and we are done.
	Hence we can assume that this is not the case.
	For some large $ N $,
	we can write
	$ A^{N} = R_{L_1} R_{L_2} $
	and
	$ B = R_{L_2} R_{L_3} $,
	such that $ L_1 $ and $ L_3 $ do not intersect.
	Hence the product
	$ A^{N} B = R_{L_1} R_{L_3} $
	is hyperbolic.
	Using the base
	$ (\azero, \azero^{N} \bzero) $,
	we are in the situation
	where $ A $ and $ B $ are hyperbolic
	and we can apply the previous case.

	\begin{figure}[h]
		\centering
		\subfloat{
			\includegraphics[scale=0.3]{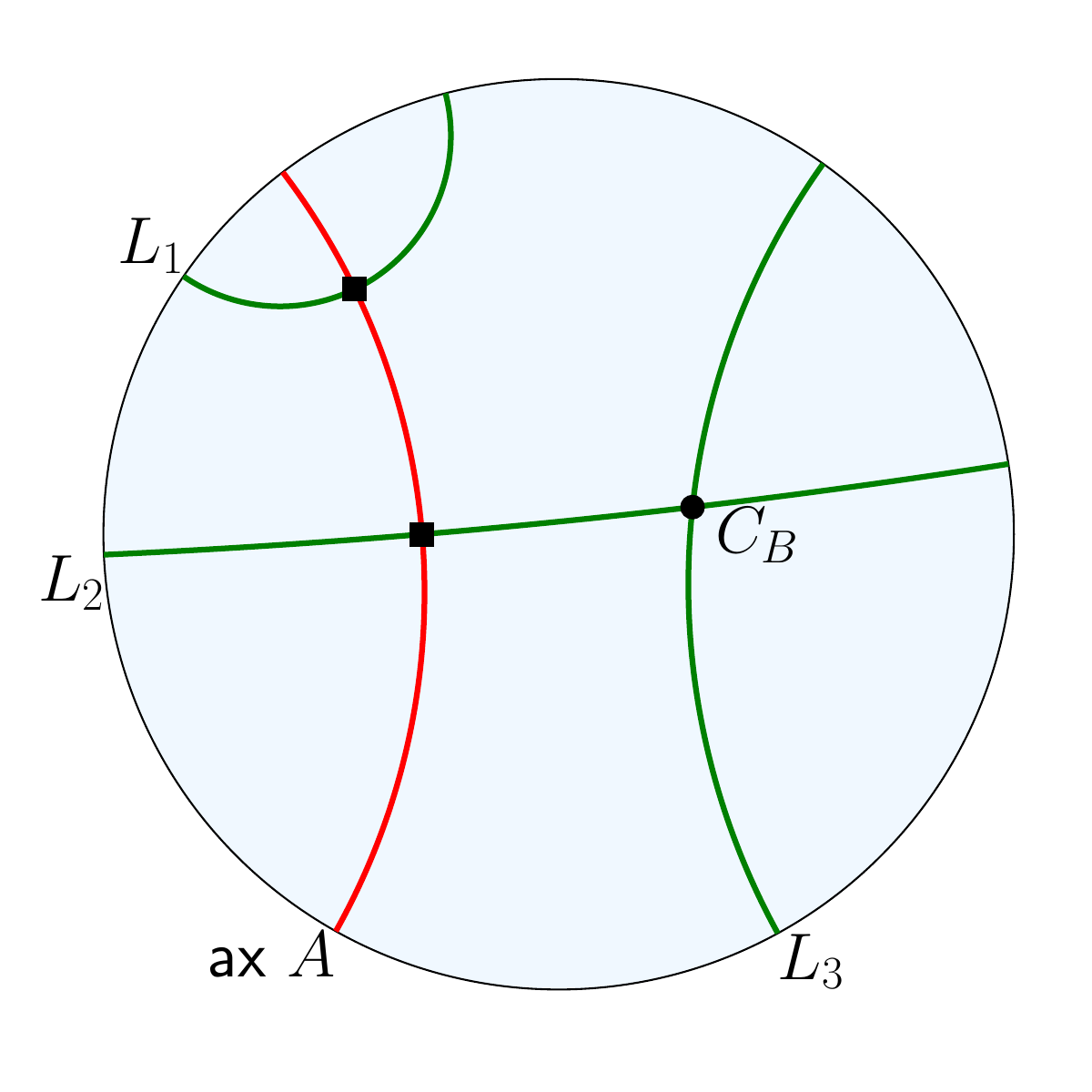}
		}
		\subfloat{
			\includegraphics[scale=0.3]{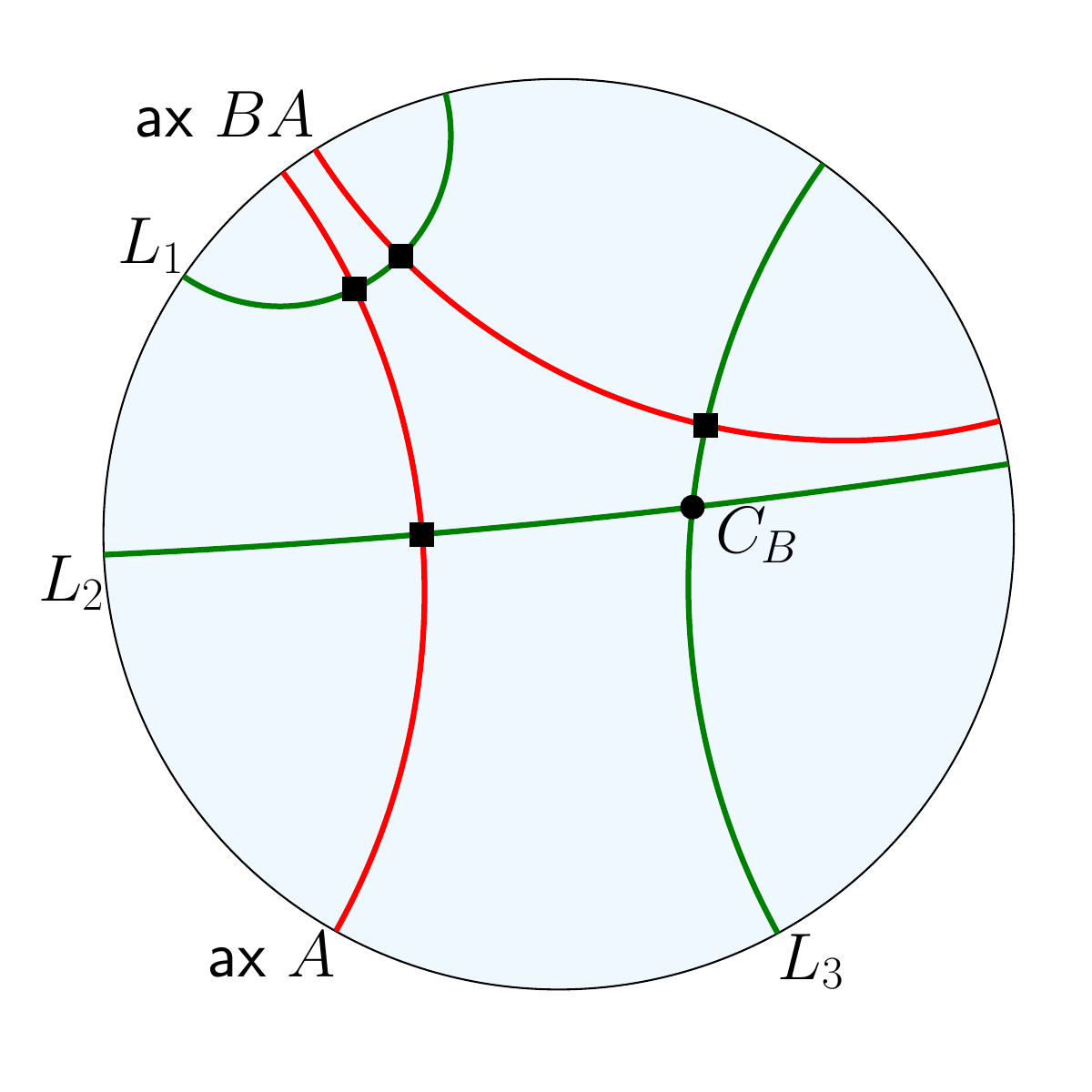}
		}
		\caption{Case $ A $ hyperbolic and $ B $ elliptic}
		\label{fig:HH2}
	\end{figure}
\end{proof}

	\begin{proof}[Proof of Lemma \ref{lem:simple_hyp}]
		We can assume that
		$ A = \rho(\azero) $
		and
		$ B = \rho(\bzero) $
		are not hyperbolic.
		Suppose that one of them is parabolic,
		say $ A $.
		As usual,
		we can write
		$ A = R_{L_1} R_{L_2} $
		and
		$ B = R_{L_2} R_{L_3} $.
		A power of $ A $
		can be written
		$ A^{N} = R_{L_1^N} R_{L_2} $,
		where $ L_1^{N} $ converges to
		the center $ C_A $ of $ A $,
		so does not
		intersect $ L_3 $
		for $ N $ large enough.
		Then
		$ A^{N} B = R_{L_1^N} R_{L_3} $
		is hyperbolic,
		and the simple curve
		$ \azero^{N} \bzero $
		answers the question
		(see Figure~\ref{fig:PE}).
		Note that this argument works equally well
		if $ B $ is parabolic or elliptic.
		\begin{figure}[t]
			\centering
			\subfloat{
				\includegraphics[scale=0.3]{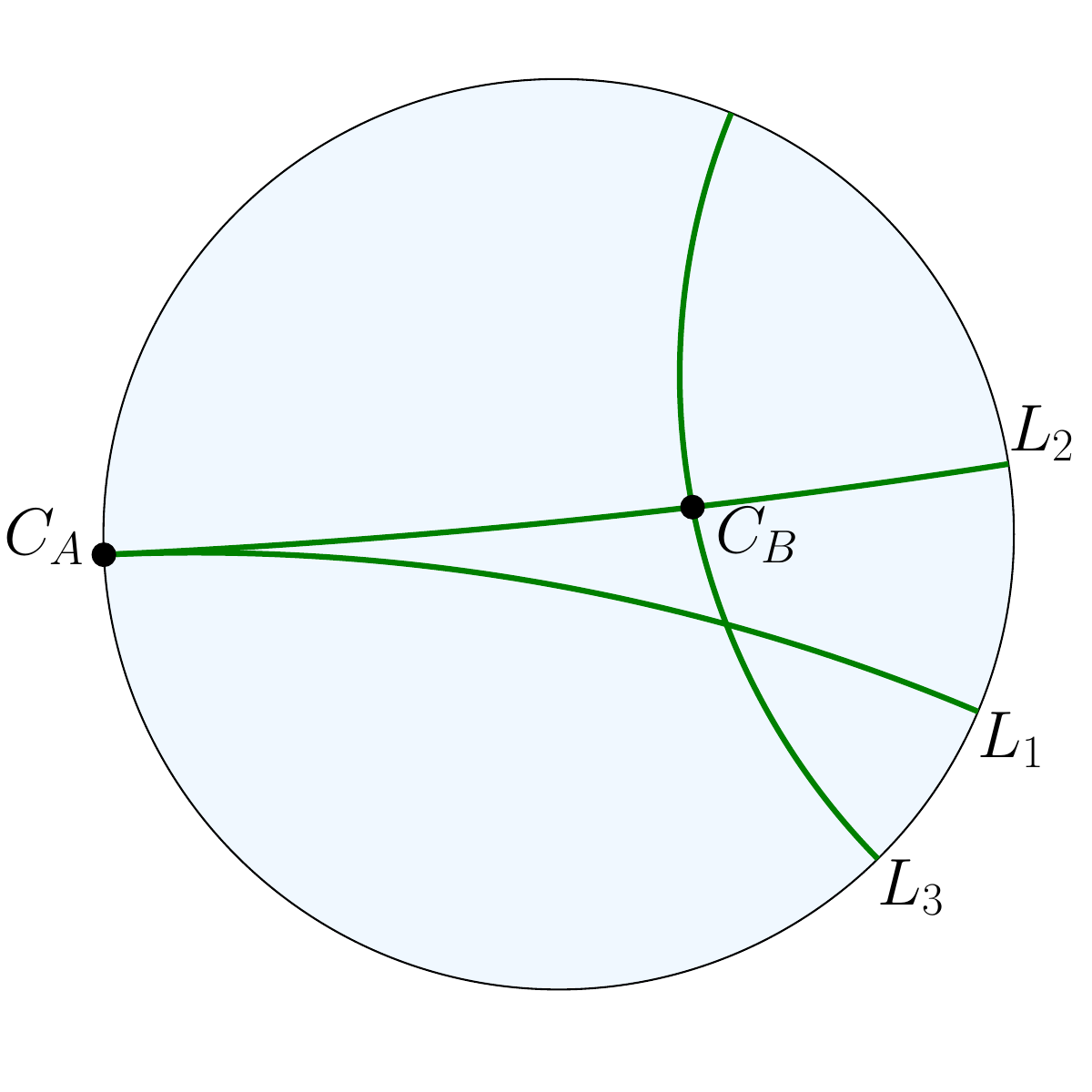}
			}
			\subfloat{
				\includegraphics[scale=0.3]{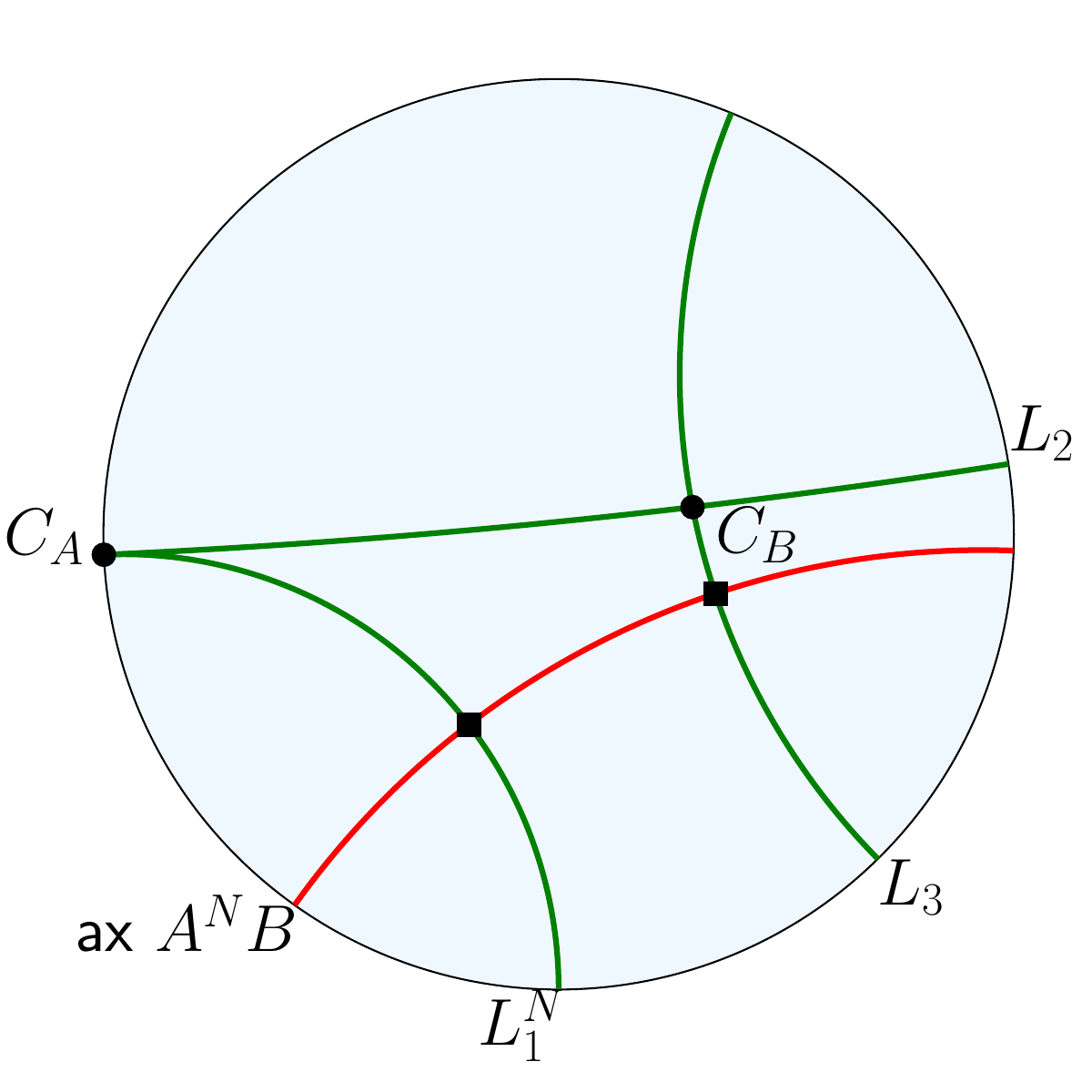}
			}
			\caption{$A$ parabolic and $B$ elliptic}
			\label{fig:PE}
		\end{figure}

		The remaining case is when $A$ and $B$ are both elliptic.
		In that case, they do not share the same center, as the representation is not abelian.
		If $A$ has infinite order, then by writing again $A^N=R_{L_1^N}R_{L_2}$ for all $N$ and
		$B=R_{L_2}R_{L_3}$, we can choose $N$ so that $L_1^N$ is disjoint from $L_3$ and
		it follows that $A^NB$ is hyperbolic. Thus, if $A$, or $B$ has infinite
		order we may use the preceding cases.

		Finally, suppose for contradiction that for every basis $(a,b)$, $A=\rho(a)$
		and $B=\rho(b)$ are elliptic of finite order. In particular $BA$ is elliptic,
		and when we write $A=R_{L_2}R_{L_1}$ and $B=R_{L_3}R_{L_2}$ as in
		Figure~\ref{fig:EE_trig}, the geodesics $L_1$ and $L_3$ always intersect,
		in the center of the rotation $BA$. In this way, to any basis we associate
		the triangle formed by the centers $C_A$, $C_B$ and $C_{BA}$.
		Up to exchanging $A$ and $B$, and up to replace $A$ with $A^{-1}$,
		we can assume that the angle at $C_A$ is at least $\pi/2$.
		This implies that the distance between $C_B$ and $C_{BA}$ is (strictly)
		greater than the distance between $C_A$ and $C_B$, thus, changing the
		basis $(a,b)$ for the basis $(ba, b)$, and iterating this process, gives
		rise to an infinite sequence of bases $(a_n,b_n)$ where the distance
		between $C_{A_n}$ and $C_{B_n}$ is strictly increasing.

		\begin{figure}[h!]
			\centering
			\includegraphics[scale=0.25]{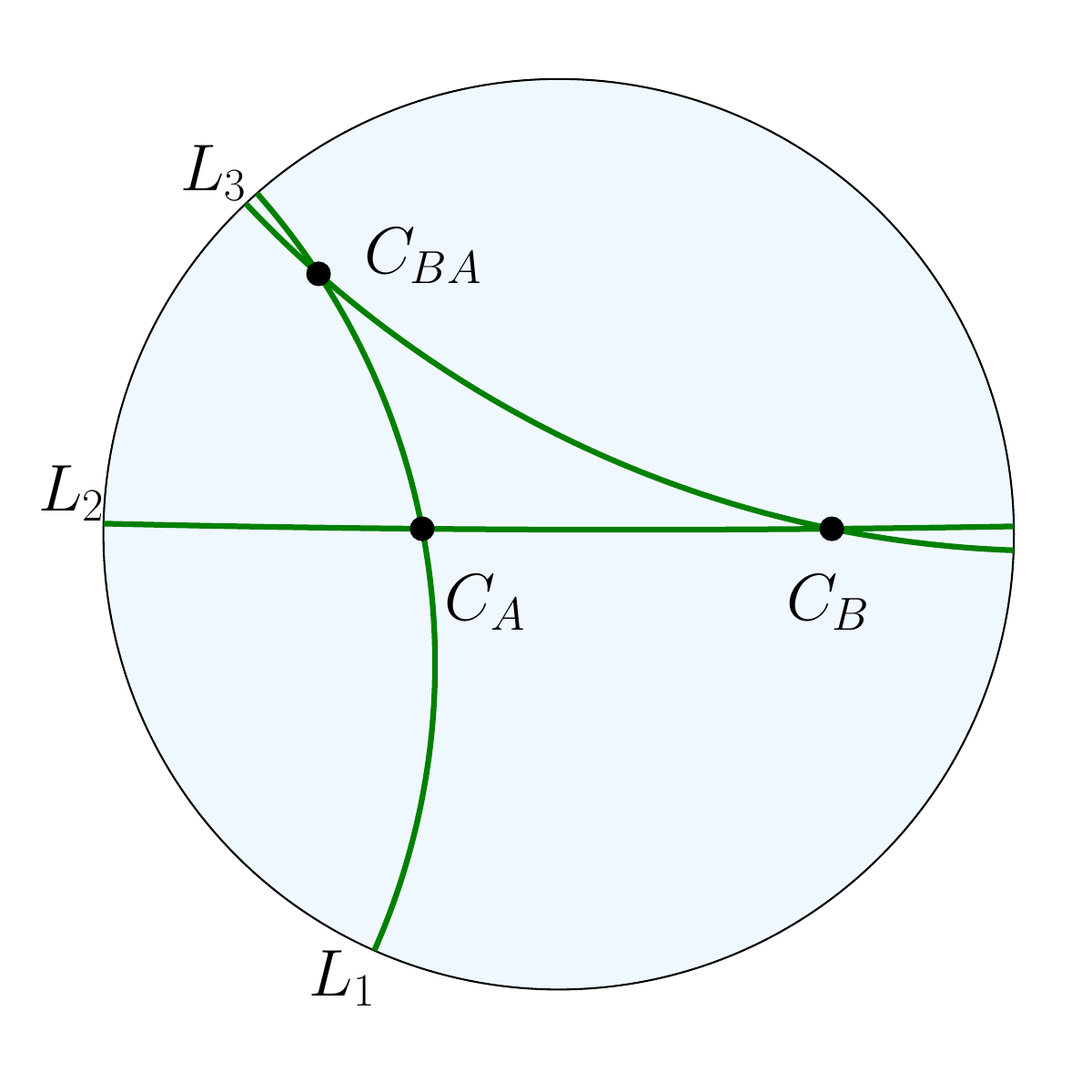}
			\caption{Triangle assosciated to a basis}
			\label{fig:EE_trig}
		\end{figure}

		On the other hand, by a classical lemma due to Selberg \cite{Selberg},
		the image group $\Gamma=\langle A,B\rangle\subset\mathrm{PSL}_2(\R)$ admits a
		finite-index torsion-free subgroup $\Gamma_0$.
		Thus, there exists an integer $n_0$ such that for every element
		$\gamma\in\langle a,b\rangle$, we have $\rho(\gamma)^{n_0}\in\Gamma_0$.
		When $\gamma$ represents a nonperipheral simple closed curve,
		this implies $\rho(\gamma)^{n_0}=1$, since $\rho(\gamma)$ is a finite-order
		element and $\Gamma_0$ is torsion-free. It follows that the angles of
		the triangle $(C_A,C_B,C_{BA})$ lie in a finite set. Since the angles
		of a triangle determine the lengths of its sides, the distance between
		$C_A$ and $C_B$ can take only finitely many values; this contradiction
		proves Lemma~\ref{lem:simple_hyp}.
	\end{proof}


\section{Construction of a fundamental domain in the de Sitter space}
\label{section-affirmation2}
In this section, we conclude the proof of Theorem
\ref{theoremintro}
by constructing
a fundamental
domain in 
the de Sitter space for
any Euler class
zero
non-dihedral
representation.
Thanks to
the
normal form
obtained in
Lemma \ref{lemma-affirmation1},
the proof 
of Theorem
\ref{theoremintro}
boils down to the following
two claims to be proved below.
\begin{lemma}
\label{lemma-affirmation2}
Let $\rho\colon\piun{\Tn{2}\setminus\zero}
\to\PSL{2}$
be a morphism, such that
$A\coloneqq\rho(\azero)$ 
and $B\coloneqq\rho(\bzero)$ 
satisfy the following
for some free basis 
$(\azero,\bzero)$ of 
$\piun{\Tn{2}\setminus\zero}$:
\begin{equation}
\label{equation-conditionsABaffirmation2}
\left\{
\begin{aligned}
 & A\in\PSL{2} \text{~is hyperbolic}, \\
 & \text{the non-oriented axes~} 
 \axisH{A} \text{~and~} 
 \axisH{B^{-1}AB}
 \text{~of~} A \text{~and~} B^{-1}AB
 \text{~are distinct and
 meet in~} \Hn{2}.
 \end{aligned}
 \right.
\end{equation}
Then, there exists a class A 
de Sitter structure on $\Tn{2}$
with unique singular point $\zero$,
and of holonomy equal to $\rho$.
\end{lemma}

\begin{lemma}
\label{lemma-holonomyclassAdihedral}
Let $\rho\colon\piun{\Tn{2}\setminus\zero}\to\PSL{2}$ 
be the holonomy morphism of a
class A de Sitter structure on $\Tn{2}$
with a unique singular point at $\zero$.
Then $\rho(\piun{\Tn{2}\setminus\zero})$
does not admit any invariant geodesic in $\Hn{2}$.
In particular,
$\rho$ is a non-dihedral representation. 
\end{lemma}

\subsection{Lorentzian angles}
\label{subsubsection-Lorentzianangles}
We will use
the following natural 
notion of Lorentzian angles.
\begin{definition}[\cite{birmanGaussBonnetTheorem2dimensional1984}]\label{definition-timespaceLorentzianangle}
Let $P$ be an oriented plane endowed with a Lorentzian scalar product
$\prodscal{\cdot}{\cdot}$.
For $X,Y\in P$, we denote
$\orientation{X}{Y}=1$ (respectively $-1$)
if $(X,Y)$ is a positively (resp. negatively) oriented basis.
For $(X,Y)$ two unit timelike
(respectively two unit spacelike) vectors
belonging to the same quadrant
of $P$,
the Lorentzian \emph{angle from $X$ to $Y$} is defined by
\begin{equation*}
\label{equation-definitionanglememequadrant}
\angleLorentzien{X}{Y}\coloneqq \orientation{X}{Y}
\arcosh\abs{\prodscal{X}{Y}}
\end{equation*}
with $\arcosh\colon\intervallefo{1}{+\infty}\to\R^+$
the inverse hyperbolic 
cosine function.\footnote{Note that \eqref{equation-definitionanglememequadrant} is well-defined,
since $\abs{\prodscal{X}{Y}}\geq1$ according to the
Cauchy-Schwarz inequality.}
This definition is extended to any pair $(X,Y)$
of unit timelike 
(resp. spacelike)
vectors by the relation
\begin{equation*}\label{equation-definitionangledifferentsquadrant}
\angleLorentzien{X}{Y}=\angleLorentzien{X}{-Y}.
\end{equation*}
For $a$ and $b$ any two timelike
(resp. spacelike)
(half-)geodesics of $\dS$
emanating from a point $p\in\dS$,
we will denote by
$\angleLorentziendepuis{p}{a}{b}
=\angleLorentzien{\Tan{p}{a}}{\Tan{p}{b}}$
the angle from $a$ to $b$ at $p$.
\end{definition}

For any three unit timelike (respectively spacelike)
vectors $X,Y,Z$, the relations
\begin{equation}
\label{equation-relationsangle}
\left\{
\begin{aligned}
 \angleLorentzien{-X}{-Y}&=\angleLorentzien{-X}{Y}=\angleLorentzien{X}{Y} \\
 \angleLorentzien{X}{Z}&=\angleLorentzien{X}{Y}+\angleLorentzien{Y}{Z} \\
 \angleLorentzien{X}{X}&=
 \angleLorentzien{X}{-X}=0
 \end{aligned}
 \right.
\end{equation}
directly follow from the definition
(see \cite[Lemma 1]{birmanGaussBonnetTheorem2dimensional1984}).
We emphasize
that the \emph{orthogonal} 
of a timelike (respectively spacelike) 
direction $d$ in a Lorentzian plane
is a spacelike (resp. timelike)
direction $d^\perp$.

\subsection{Some properties of de Sitter isometries}
Contrarily to $\Hn{2}$, 
the isometry $-\id\in\Biorth{1}{2}$ acts
on $\dS$.
The group $\Isom(\dS)$
of isometries of $\dS$ has therefore \emph{four} connected components,
indexed by their action on the 
time and space-orientations of $\dS$.
We give in this paragraph
a synthetic description of the geometric objects 
associated in $\dS$
to some 
of its isometries.
The reader will remark 
that the description to follow
is essentially the translation
of corresponding well-known objects in $\Hn{2}$,
under the identification of $\dS$
with the space of oriented
geodesics of $\Hn{2}$
described in Paragraph 
\ref{subsubsection-spaceorientedgeodesics}.

\subsubsection{Hyperbolic isometries}
\label{subsubsection-hyperbolicelementsdS}
A hyperbolic element $g\in\Bisozero{1}{2}$ has exactly 
six fixed points on $\mathbf{P}^+(\R^{1,2})$:
\begin{itemize}
\item two fixed points $g^\infty_-$ and $g^\infty_+$ on $\partial_\infty^+\dS$
which are respectively repulsive and attractive within $\overline{\Hn{2}}$,
and two corresponding fixed points $-g^\infty_\pm$ on $\partial_\infty^-\dS$;
\item two fixed points $\pm\point{g}$ in $\dS$,
with $\point{g}^\infty_\alpha=g^\infty_-$ and
$\point{g}^\infty_\beta=g^\infty_+$.
\end{itemize}
Note that $\point{g^{-1}}=-\point{g}$,
since $\axisH{g^{-1}}
=-\axisH{g}$ 
is $\axisH{g}$
with the opposite orientation.
The unique $g$-invariant
projective line of $\mathbf{P}^+(\R^{1,2})$
is $(\pm\point{g})^\perp$.
It traces:
\begin{itemize}
    \item in $\Hn{2}$: the $g$-invariant hyperbolic axis 
    $\axisH{g}$
    which is the oriented geodesic going from
    $g^\infty_-$ to $g^\infty_+$
    (and in the past copy of $\Hn{2}$, the corresponding axis
    $-\axisH{g}$);
    \item in $\dS$:
    two $g$-invariant
    future-oriented timelike geodesics 
    denoted by 
    $\axisdS{g}$
    and $-\axisdS{g}$,
    respectively converging to $g^\infty_+$ and $g^\infty_-$
    in the future.
\end{itemize}
We denote by $\translation{g}>0$ the \emph{translation length}
of $g$, characterized by:
\begin{equation}
    \label{equation-translationlength}
    \angleLorentziendepuis{\point{g}}{d}{g(d)}=\translation{g}
    \text{~and~}
    \angleLorentziendepuis{\point{g}}{\mathcal{C}}{g(\mathcal{C})}=-\translation{g}
\end{equation}
for any timelike (respectively spacelike) geodesic 
$d$ (resp. $\mathcal{C}$) of $\dS$ through $\point{g}$.

\subsubsection{Symmetries}
\label{subsubsection-symmetriesdS}
We describe two 
useful kinds
of order-two
isometries of $\dS$.
\par\emph{Central symmetry $s_{\mathcal{C}}$ 
along a spacelike geodesic $\mathcal{C}\subset\dS$.}
The trace on $\dS$ of the
central symmetry of $\Hn{2}$ around a point $p\in\Hn{2}$
will be called 
the \emph{central symmetry 
$s_{\mathcal{C}}$ 
along the spacelike geodesic $\mathcal{C}$}
of $\dS$ orthogonal to $p$.
Note that $-s_{\mathcal{C}}$ is the 
orthogonal symmetry with respect 
to $\mathcal{C}$.
The symmetry $s_{\mathcal{C}}\in\Bisozero{1}{2}$
is an order-two isometry
preserving timelike and spacelike orientations,
and whose action on $\dS$ is described as follows.
\begin{itemize}
    \item The restriction of $s_{\mathcal{C}}$
    to $\mathcal{C}$ is the half-turn
    $s_{\mathcal{C}}\restreinta_{\mathcal{C}}
    =-\id_{\mathcal{C}}$.
    \item Let $q\in\dS\setminus\mathcal{C}$ and
    $d\subset\dS$ be the unique future-oriented 
    timelike geodesic
    passing through $q$
    and orthogonal to $\mathcal{C}$.
    Then $s_{\mathcal{C}}(q)$ is the unique point of
    $-d$ at oriented distance 
    $r$ from $\mathcal{C}$,
    with $r$ the oriented distance from $q$ to 
    $\mathcal{C}$ on $d$.
\end{itemize}
The following equality directly follows from the definition.
\begin{fact}
    \label{fact-proprietesC}
    For any spacelike geodesic $\mathcal{C}'$
    through $q\in\mathcal{C}\cap\mathcal{C}'$:
    $\angleLorentziendepuis{q}{\mathcal{C}}{s_\mathcal{C}(\mathcal{C}')}
    =-\angleLorentziendepuis{q}{\mathcal{C}}{\mathcal{C}'}$.
\end{fact}
\par\emph{Central symmetry $s_m$ around a point $m\in\dS$.}
The de Sitter space is a Lorentzian symmetric space,
and the geodesic \emph{symmetry around a point
$m\in\dS$} is an order-two isometry $s_m\in\Biorth{1}{2}$
reversing both the timelike and the spacelike 
orientations of $\dS$
(hence preserving its orientation).
Note that $s_m=s_{-m}$,
and that $-s_m$ is the trace in $\dS$
of the orthogonal symmetry
of $\Hn{2}$ with respect
to the oriented geodesic 
$(\pm m)^\perp\cap\Hn{2}$
(which incidentally proves the existence
of $s_m$).
The orthogonal 
$(\pm m)^\perp\subset
\R^{1,2}$ 
intersects $\dS$
along two timelike geodesics,
and the one on the right,
from the point
of view of an observer 
positioned at $m$
and looking at $\Hn{2}$, 
is denoted
by $m^\perp$.
The restriction of $s_m$
to $\pm (m^\perp)$ is 
$-\id_{\pm(m^\perp)}$.
\begin{fact}
    \label{fact-caracterisationsm}
    Let $\varphi\in\Biorth{1}{2}$ 
    reverse the timelike and spacelike orientations
    and such that $\varphi(p)=-p$ for $p\in\dS$.
    Then $\varphi=s_m$ for a unique $m\in p^\perp$.
\end{fact}
\begin{proof}
    Since $\varphi(p)=-p$,
    $\varphi\in\Biorth{1}{2}$ preserves the 
    timelike plane $(\pm p)^\perp$.
    Since $\varphi(p)=-p$ while
    $\varphi$ preserves the orientation
    and reverses the timelike orientation,
    we must thus have $\varphi(p^\perp)=p^\perp$.
    Recall that here,
    $p^\perp$ denotes
    the timelike geodesic
    of $\dS$ orthogonal
    to $p$ and on the right
    of $p$ when looking at $\Hn{2}$.
    Now $\varphi$ is an orientation reversing isometry
    of the anti-Euclidean line $p^\perp$
    and has thus a unique fixed point $m\in p^\perp$.
    Since $\varphi$ is an isometry,
    it also preserves the spacelike geodesic
    $\mathcal{C}$ passing through $m$ (hence through $-m$)
    and orthogonal
    to $p^\perp$, acting on it as the symmetry around
    $\pm m$.
    The differential of $\varphi$ finally equals
    the one of $s_m$.
    In other words,
    $\varphi\circ s_m\in\Stab_{\Bisozero{1}{2}}(m)$
    has a trivial differential and is thus trivial,
    concluding the proof.
\end{proof}

\subsection{Proof of Lemma
\ref{lemma-affirmation2}}
\begin{figure}
	\begin{center}
		\def\svgwidth{1.1\columnwidth}
			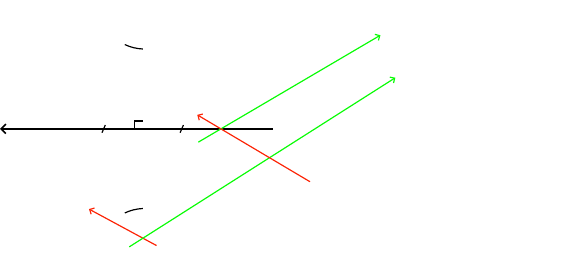
	\end{center}
	\caption{Construction of the points $p$ and $A(p)$.}
			\label{figure-pAp}
\end{figure}

The constructions to come
are illustrated 
in Figure \ref{figure-pAp}
where they
are represented in an
affine chart
of $\dS$.
Since the axes
$\axisH{A}$
and $\axisH{B^{-1}A^{-1}B}
=-\axisH{B^{-1}AB}$ 
intersect at
a unique point
of $\Hn{2}$,
the fixed points $\point{A}$ and $\point{B^{-1}A^{-1}B}$
belong to a common spacelike geodesic $\mathcal{C}\subset\dS$.
Let $\mathcal{C}_1\subset\dS$ 
be the unique spacelike geodesic through
$\point{A}$ such that
\begin{equation}
    \label{equation-C1}
    \angleLorentziendepuis{\point{A}}{\mathcal{C}}{\mathcal{C}_1}
    =\frac{\eta}{2},
\end{equation}
with $\eta\coloneqq\translation{A}>0$ 
the translation length of $A$
(hence of $B^{-1}A^{-1}B$).
Since any spacelike geodesic of $\dS$ is 
stable by $-\id$, note that 
$-\point{A}\in\mathcal{C}\cap\mathcal{C}_1$.
Hence $s_\mathcal{C}s_{\mathcal{C}_1}(\point{A})
=s_\mathcal{C}(-\point{A})=\point{A}$,
with $s_{\mathcal{C}}$
the central symmetry along
$\mathcal{C}$.
Since $s_{\mathcal{C}}s_{\mathcal{C}_1}(\mathcal{C}_1)
=s_{\mathcal{C}}(\mathcal{C}_1)$, 
Fact \ref{fact-proprietesC}
and the definition \eqref{equation-C1}
of $\mathcal{C}_1$ show on the other hand that
$\angleLorentziendepuis{\point{A}}{\mathcal{C}}{s_{\mathcal{C}}s_{\mathcal{C}_1}(\mathcal{C}_1)}=-\angleLorentziendepuis{\point{A}}{\mathcal{C}}{\mathcal{C}_1}=-\frac{\eta}{2}$.
The Chasles relation
\eqref{equation-relationsangle}
shows then that
$\angleLorentziendepuis{\point{A}}{\mathcal{C}_1}{s_\mathcal{C}s_{\mathcal{C}_1}(\mathcal{C}_1)}
=-\eta$,
which equals
$\angleLorentziendepuis{\point{A}}{\mathcal{C}_1}{A(\mathcal{C}_1)}$
according to \eqref{equation-translationlength}.
Since
$s_\mathcal{C}s_{\mathcal{C}_1}\in\Stab_{\Bisozero{1}{2}}(\point{A})$ is entirely determined
by its action on spacelike directions,
this shows that
\begin{equation}
\label{equation-decompositionA}
    A=s_\mathcal{C}s_{\mathcal{C}_1}.
\end{equation}
Turning our attention to 
the spacelike geodesic
$\mathcal{C}_2\subset\dS$ through
$\point{B^{-1}A^{-1}B}$ satisfying
$\angleLorentziendepuis{\point{B^{-1}A^{-1}B}}{\mathcal{C}_2}{\mathcal{C}}
    =\frac{\eta}{2}$,
symmetric arguments
show that
\begin{equation}
\label{equation-decompositionB}
    B^{-1}A^{-1}B=s_{\mathcal{C}_2}s_{\mathcal{C}}.
\end{equation}
Since $s_{\mathcal{C}}$ has order two,
\eqref{equation-decompositionA}
and \eqref{equation-decompositionB}
together show that
\begin{equation*}
\label{equation-decompositioncommutateur}
    B^{-1}A^{-1}BA=s_{\mathcal{C}_2}s_{\mathcal{C}_1}.
\end{equation*}
\par The spacelike geodesics
$\mathcal{C}_1$ and $\mathcal{C}_2$
have two intersection points
$\pm p\in\dS$,
oriented for
$\point{A}$ to belong to the segment
$\intervalleff{-p}{p}_{\mathcal{C}_1}$
of the oriented circle $\mathcal{C}_1$
(hence $\point{B^{-1}A^{-1}B}
\in\intervalleff{p}{-p}_{\mathcal{C}_2}$).
Note that $p$ is a fixed point of
$B^{-1}A^{-1}BA=s_{\mathcal{C}_2}s_{\mathcal{C}_1}$
since $p\in\mathcal{C}_1\cap\mathcal{C}_2$.
Let $d$ be the unique timelike geodesic through
$p$ orthogonal to $\mathcal{C}$,
and $m$ be the unique intersection point 
of $d$ with $\mathcal{C}$.
Since $s_{\mathcal{C}_1}(p)=-p$,
$-d$ is the unique timelike geodesic through
$-p$ orthogonal to $\mathcal{C}$.
By the definition 
of $s_\mathcal{C}$ (see paragraph 
\ref{subsubsection-symmetriesdS}),
$A(p)=s_\mathcal{C}\circ s_{\mathcal{C}_1}(p)$
is thus the unique point of $d$
so that $m$ is the middle of the segment
$\intervalleff{A(p)}{p}_d$.
Since 
$\angleLorentziendepuis{\point{A}}{\mathcal{C}}{\mathcal{C}_1}
=\angleLorentziendepuis{\point{B^{-1}A^{-1}B}}{\mathcal{C}_2}{\mathcal{C}}$,
Figure \ref{figure-pAp}
is symmetric with respect to $d$.
In particular, $m$ is also the middle point
of the segment $\intervalleff{\point{A}}{\point{B^{-1}A^{-1}B}}_{\mathcal{C}}$. 
Therefore $s_m(\point{A})=\point{B^{-1}A^{-1}B}$,
with $s_m$ the central symmetry around $m$.
Observing that
$\point{B^{-1}A^{-1}B}=B^{-1}(\point{A^{-1}})$,
we obtain thus
$B s_m(\point{A})=\point{A^{-1}}=-\point{A}$.
According to Fact \ref{fact-caracterisationsm},
there exists therefore a point 
$q\in\point{A}^\perp$ so that
$B s_m=s_q$, namely
\begin{equation*}
    \label{equqtion-decompositionB}
    B=s_q s_m.
\end{equation*}
\par Replacing $B$ by $A^NB$ for some $N\in\Z_-$
amounts to replace the free basis $(a,b)$
by $(a,a^N b)$
(\emph{i.e.} to replace $\rho$
by its image under the N\textsuperscript{th}
iterate of the Dehn twist around $a$).
Since this does not change the properties
\eqref{lemma-affirmation2}
satisfied by $A$ and $B$,
we can replace $B$ by $A^N B$ without lost of generality,
hence assume
$q$ to be as close from $-A^\infty_-$ as we want.
Indeed, $q$
belongs to the interval
$\point{A}^\perp\setminus\{\pm\point{A}\}$
on which $A$ has no fixed point,
hence $A^{-n}(q)$ converges to the repulsive 
fixed point $-A^\infty_-$
of $A$ on the closure of $\point{A}^\perp$
and is thus as close as we want from $-A^\infty_-$.
Since $A^{-2n}B s_m$ is the central symmetry around
$A^{-n}(q)$, this shows our claim.
\par Observe now that $q$ is in the timelike past
of both $p$ and $A(p)$, 
if it is close enough to $-A^\infty_-$.
The future $\alpha$-leaf of $\point{A}$
intersects indeed the past $\beta$-leaf of $A(p)$
at a point $q'$, and the interval
$\intervalleoo{q'}{\infty}_{\alpha}$
of this future $\alpha$-leaf beyond $q'$
is in the timelike past of $A(p)$,
hence of $p$
(see Figure \ref{figure-pAp}).
Since $q$ can be chosen as close to
$-A^\infty_-$,
hence to $\intervalleoo{q'}{\infty}_{\alpha}$
as we want, this shows our claim.
\begin{figure}[h]
	\begin{center}
		\def\svgwidth{1.1\columnwidth}
			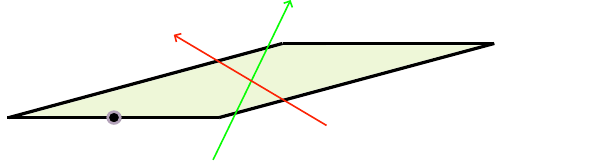
	\end{center}
	\caption{Construction of the points $B(p)$ and $BA(p)$.}
			\label{figure-symmetryq}
\end{figure}
\par We eventually conclude 
with a construction
illustrated in Figure \ref{figure-symmetryq}.
Since $q$ is in the timelike past of 
$p$ and $A(p)$,
$s_q(p)=BA(p)=AB(p)$ 
and $s_q(A(p))=B(p)$
are respectively in the timelike pasts of
$p$ and $A(p)$.
The respective future geodesic segments 
$\intervalleff{q}{p}$ and $\intervalleff{q}{A(p)}$
from $q$ to
$p$ and $A(p)$
being in the same timelike cones,
the broken geodesic segments
$\intervalleff{B(p)}{q}\cdot\intervalleff{q}{p}$
and $\intervalleff{AB(p)}{q}\cdot\intervalleff{q}{A(p)}$
are moreover timelike curves.
Therefore, $B(p)$ and $AB(p)=BA(p)$ are respectively
in the timelike pasts of $p$ and $A(p)$.
There exists thus timelike geodesic
segments $\intervalleff{B(p)}{p}$
and $\intervalleff{AB(p)}{A(p)}=A(\intervalleff{B(p)}{p})$
between those points.
Since Figure \ref{figure-symmetryq}
is symmetric with respect to $q$,
those timelike geodesic segments
bound with $\intervalleff{A(p)}{p}$
and $\intervalleff{BA(p)}{B(p)}=B(\intervalleff{A(p)}{p})$
a polygon $\mathcal{P}\subset\dS$.
The quotient of $\mathcal{P}$
by the isometries $A$ and $B$ 
between its edges
is a de Sitter torus $T$ 
with a unique singular
point at the class $x$ of the vertices,
as seen in
Paragraph 
\ref{subsubsection-exemplestoresdS}.
\begin{fact}
    \label{fact-quotientisclassA}
The de Sitter torus $T$
is class A,
\emph{i.e.} its lightlike
foliations have distinct
asymptotic cycles.
\end{fact}
\begin{proof}
Let $\mathcal{F}^{\tilde{T}}_\alpha$
and
$\mathcal{F}^{\tilde{T}}_\beta$
denote the respective lifts of
the $\alpha$ and $\beta$
lightlike foliations
$\mathcal{F}^T_{\alpha/\beta}$
of $T$ to its
universal cover 
$\pi\colon\tilde{T}\to T$.
We recall that the polygon 
$\mathcal{P}$ is contained
in an affine chart
of $\dS$
where the lightlike leaves
are 
(the traces in the affine chart of)
affine lines.
Since the isometries
$A$ and $B$ preserve
the lightlike foliations
$\mathcal{F}_{\alpha/\beta}$
of $\dS$,
$(\mathcal{F}^{\tilde{T}}_\alpha,
\mathcal{F}^{\tilde{T}}_\beta)$
is therefore 
topologically conjugated
to a pair
of transverse
linear foliations
of the plane.
Namely,
there exists
two lines
$D_\alpha$ and $D_\beta$
of $\R^2$
and a homeomorphism 
$f$
from $\tilde{T}$ to $\R^2$
sending 
$\mathcal{F}^{\tilde{T}}
_{\alpha/\beta}$
to the linear foliation
$\mathcal{F}_{D_{\alpha/\beta}}$
of $\R^2$
induced by $D_{\alpha/\beta}$.
Note moreover
that the lines
$D_\alpha$ and $D_\beta$
are distinct,
since the 
linear foliations
$\mathcal{F}_{D_{\alpha}}$
and
$\mathcal{F}_{D_{\beta}}$
are transverse.
Identifying $\R^2$
with the homology group
$\Homologie{1}{\R}{T}$
through the isomorphism
induced by
$\pi\circ f^{-1}$,
the projective asymptotic
cycle of 
$\mathcal{F}_{\alpha/\beta}^T$
is simply the line
$D_{\alpha/\beta}$.
This shows that
$\mathcal{F}_{\alpha}^T$
and
$\mathcal{F}_{\beta}^T$
have distinct asymptotic
cycles,
which concludes the proof
of the fact.
\end{proof}

\par Let $a$ (respectively $b$)
denote the free homotopy class of closed curves
in $T\setminus\{x\}$ defined by the projection
of an arc in the interior of
$\mathcal{P}$ going from the open edge
$\intervalleoo{B(p)}{p}$ to $\intervalleoo{AB(p)}{A(p)}$
(resp. from
$\intervalleoo{A(p)}{p}$ to $\intervalleoo{BA(p)}{B(p)}$).
This marking defines
an isotopy class 
of de Sitter structure
of $\Tn{2}$ with unique 
singular point $\zero$,
isometric to $T$ through an isometry
sending $(\azero,\bzero)$
to $(a,b)$
and $\zero$ to $x$.
The holonomy of this structure
is by construction conjugate 
to $\rho$
which concludes the proof of Lemma
\ref{lemma-affirmation2}.

\subsection{Proof of Lemma \ref{lemma-holonomyclassAdihedral}}
We recall that $\dS$ identifies
$\Bisozero{1}{2}$-equivariantly
with $(\partial_\infty^+\dS)^{(2)}$
through the map
\eqref{equation-identificationespacegeodesiquesH2}.
Since $\partial_\infty^+\dS$
can itself be projectively identified with
$\RP{1}$,
$\dS$ is eventually identified
with
\begin{equation*}
 \dSancien\coloneqq(\RP{1})^{(2)}
=(\RP{1})^2
\setminus\enstq{(x,x)}{x\in\RP{1}},
\end{equation*}
equivariantly with respect to 
an isomorphism from
$\Bisozero{1}{2}$ to $\PSL{2}$.
We work in this paragraph with the model
$\dSancien$,
and identify
$\RP{1}$ to $\R\cup\{\infty\}$
on which $\PSL{2}$ acts by homographies.
We will sketch the construction
of class A singular $\dS$-tori
inside $\dSancien$,
and refer to
\cite[\S 4.3 and Proposition 4.11]{mion-moutonRigiditySingularDeSitter2024}
for more details
and proofs of the claims.
\par
\begin{figure}[h]
	\begin{center}
		\def\svgwidth{0.8 \columnwidth}
			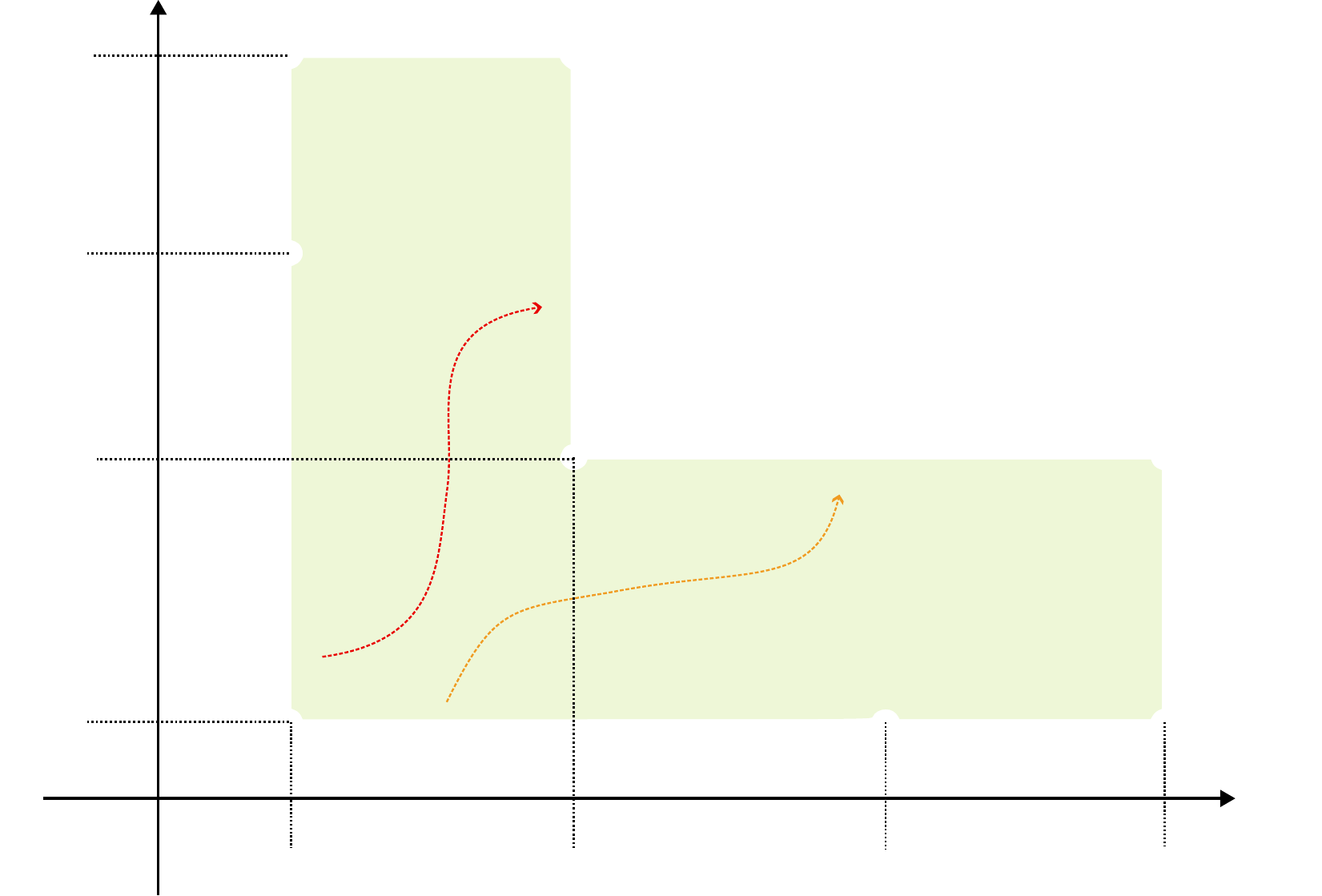
	\end{center}
	\caption{The class A singular $\dS$-torus
	$\mathcal{T}_{\theta,x,y}$.}
			\label{figure-gluingLshaped}
\end{figure}

 For any
$x\in\intervalleoo{1}{\infty}$
and $y\in\intervalleoo{0}{1}$,
there exists in $\dSancien$ a
unique polygon
$\mathcal{L}_{\theta,x,y}$
of area $\theta$
represented in
Figure \ref{figure-gluingLshaped},
having horizontal and vertical edges
in $(\RP{1})^2$
(namely lightlike geodesic edges
in $\dS$)
and passing through the vertices 
of coordinates
$(1,0)$ and $(x,y)$.
Any
$x'\in\intervalleoo{1}{\infty}$
and $y'\in\intervalleoo{0}{y_+}$
moreover define unique\footnote{Indeed,
$\PSL{2}$ acts simply transitively
on proper $\alpha$ (respectively $\beta$)
lightlike segments of $\dSancien$.}
identifications of the resulting edges
of $\partial\mathcal{L}_{\theta,x,y}$
by isometries in $\PSL{2}$
of combinatorics
indicated in
Figure \ref{figure-gluingLshaped}.
The quotient of
$\mathcal{L}_{\theta,x,y}$ by these
edge identifications
is a class A $\dS$-torus 
of area $\theta$ and with
at most three singularities
(at the projections of the vertices
of $\mathcal{L}_{\theta,x,y}$).
There exist
unique parameters $(x',y')_{(x,y)}$
for which the projection $p$
of the vertex of coordinates $(1,0)$
is the unique singularity.
The resulting $\dS$-torus is
denoted by $\mathcal{T}_{\theta,x,y}$.
\par We consider 
on $\mathcal{T}_{\theta,x,y}\setminus\{p\}$
the free homotopy classes
$a$ and $b$ of closed curves
defined by the arcs of the same names
in the interior of $\mathcal{L}_{\theta,x,y}$
(indicated in Figure 
\ref{figure-gluingLshaped}).
They define a free basis of
$\piun{\mathcal{T}_{\theta,x,y}\setminus\{p\}}$,
and we denote by $\mzero_{\theta,x,y}$
the isotopy class of $\dS$-structures
on $\Tn{2}$ having a unique singularity at $\zero$,
and isometric to
$\mathcal{T}_{\theta,x,y}$ through an isometry
sending $(\azero,\bzero)$ to $(a,b)$.
According to
\cite[Theorem 9.6]{mion-moutonRigiditySingularDeSitter2024},
any class A $\dS$-structure
of area $\theta$
with a unique singularity
is of the form $\mzero_{\theta,x,y}$.
Note that the holonomy $\rho$ of 
$\mzero_{\theta,x,y}$ is characterized
by
\begin{equation*}
    \label{equation-rhomxy}
    \rho(\azero)=A
    \text{~and~}
    \rho(\bzero)=B.
\end{equation*}
\begin{proof}[Proof of Lemma \ref{lemma-holonomyclassAdihedral}]
    Assume by contradiction that
$\rho$ is dihedral,
hence that its image preserves a geodesic
in $\Hn{2}$.
All the hyperbolic elements of this image
must then be contained in
the same one-parameter hyperbolic subgroup.
The dynamics of $A$ and $B$ on
$\RP{1}\cup\{\infty\}\cong\partial_\infty\Hn{2}$
showing that these elements are hyperbolic,
we have thus $A=B^{-t}$ for some $t\in\R$.
Since $A(1)=\infty$
while $B^{-1}(1)=x'\in\intervalleoo{1}{\infty}$,
this implies that $t>1$.
But since $B^{-1}(y_+)=0$,
$A(y_+)=B^{-t}(y_+)$
belongs then to the interval
$\intervalleoo{-\infty}{0}$.
Since $A(y_+)=y\in\intervalleff{y_+}{0}$,
this yields a contradiction
which concludes the proof.
\end{proof}

\printbibliography[title={Bibliography}]

\end{document}